\documentclass[11pt,reqno]{article}
\usepackage[margin=1in]{geometry}
\usepackage{dsfont, amssymb,amsmath,amscd,latexsym, amsthm, amsxtra,amsfonts}
\usepackage{lineno}
\usepackage[all]{xy}
\usepackage[active]{srcltx}

\usepackage{tikz}
\usepackage[round]{natbib}
\usepackage{bbm}
\usepackage{enumerate}
\usepackage{mathrsfs}
\usepackage{graphicx}
\usepackage{comment}
\usepackage{mathtools}
\usepackage{cases}
\usepackage{algorithm,algorithmic}
 \usepackage{tikz}
\usetikzlibrary{calc,arrows}
\usepackage{verbatim}
\usepackage{graphicx}
\usepackage{subfigure}
\usepackage{color}

\usepackage{tikz}
\usetikzlibrary{calc,arrows}
\usepackage{verbatim}
\usepackage{graphicx}
\usepackage{subfigure}
\usepackage{epstopdf}
\usepackage{verbatim}
\usepackage{graphicx}
\usepackage{subfigure}
\usepackage{color}
\usepackage[affil-it]{authblk}

\newtheorem{theorem}{Theorem}[section]
\newtheorem{corollary}[theorem]{Corollary}
\newtheorem{proposition}[theorem]{Proposition}

\theoremstyle{definition}
\newtheorem{definition}[theorem]{Definition}

\theoremstyle{definition}

\theoremstyle{definition}
\newtheorem{remark}{Remark}
\theoremstyle{definition}
\newtheorem{assumption}{Assumption}

\renewcommand{\epsilon}{\varepsilon}

\usepackage[pdfstartview=FitH, bookmarksnumbered=true,bookmarksopen=true, colorlinks=true, citecolor=blue, linkcolor=blue,urlcolor=blue]{hyperref}
\usepackage{graphics}
\graphicspath{{figures/}}
\title{Policy gradient algorithm for optimal singular control problems with unknown drift and cost}

\author{Xiaodong Luo\thanks{Department of Applied Mathematics, The Hong Kong Polytechnic University, Kowloon, Hong Kong 
  (\url{xiaodong.luo@polyu.edu.hk}).}
\qquad Xiang Yu\thanks{Department of Applied Mathematics, The Hong Kong Polytechnic University, Kowloon, Hong Kong 
(\url{xiang.yu@polyu.edu.hk}).}	}
\date{\vspace{-0.6in}}

\numberwithin{equation}{section}

\usepackage{amsopn}

\allowdisplaybreaks[4]

\begin{document}

\maketitle

\begin{abstract}
This paper studies continuous-time model-free reinforcement learning for singular control problems featuring the policy gradient of singular control laws. We consider a general formulation of one-dimensional state process with two-sided singular controls, allowing no-action and intervening regions as well as absorbing and reflection boundaries. We parameterize the singular control law and derive the PDE characterization of the policy gradient with mixed Neumann and Dirichlet boundary conditions. The PDE characterization leads to a probabilistic representation via the q-functions, which provides the foundation for the deterministic policy gradient algorithm. We design the detailed learning algorithms and illustrate their effective performance in two classes of applications.

\vskip 5pt\noindent
\end{abstract}

\section{Introduction}
Singular stochastic control problems have wide applications in quantitative finance where the decision maker can adjust the underlying state through cumulative interventions either continuously or instantaneously. Different models have been considered in the literature according to specific nature of these problems. In optimal dividend, irreversible reinsurance, and natural resource extraction (see \cite{jeanblanc1995optimization,kogan2001equilibrium,yan2022irreversible}, among others), the state process is typically controlled by a singular control in one direction. Meanwhile, in applications of dividend and capital injections, inventory control, and portfolio selection with transaction costs (see \cite{kulenko2008optimal,shreve1984optimal,davis1990portfolio}, among others), the state process is often controlled by two singular controls in opposite directions. Moreover, the admissible actions when approaching the boundary of the solvency region vary across formulations, allowing absorbing (\cite{matomaki2012solvability}), reflecting (\cite{kulenko2008optimal,ferrari2019optimal}), or both behaviors (\cite{lokka2008optimal,zhu2016optimal,lindensjo2020optimal}). In some model settings, the optimal policies may take single-, two-, or even multi-barrier forms, see \cite{junca2024optimal}.

Conventional approaches in solving singular control problems heavily rely on the full knowledge of the model parameters. Reinforcement learning (RL) offers a new way to learn the optimal singular control when the underlying dynamics or reward function is not fully known. Despite the significant progress for continuous-time RL in regular stochastic control problems, RL theories and algorithms for singular control problems remain relatively under-developed. Recently, \cite{liang2025reinforcement} develops a model-free q-learning framework without entropy regularization, which is to learn the singular control law by region iterations. 

Policy gradient algorithm has been a core model-free RL algorithm with vast applications. Essentially, in this type of algorithm, the policy is parameterized and updated along the gradient direction of its performance criterion. Recently, policy gradient algorithm has attracted considerable attention in continuous-time RL. Under entropy regularization, the stochastic policy gradient theory and algorithm has been studied in \cite{jia2022policya}. In the same exploratory framework, many 
further extensions have been studies in different models such as \cite{zhaopolicy2023,giegrich2024convergence,frikha2025actorcritic}. Later, \cite{cheng2025deterministic} developed the continuous-time deterministic policy gradient representation and algorithm for regular stochastic control problems without entropy regularization. Some subsequent contributions along this direction can be found in \cite{cheng2026actorcritic,guo2026deterministic,bo2026boundaryaware}.

For singular stochastic control problems, how to design a proper entropy regularization is still an open problem, which makes the learning of deterministic singular control policy, i.e., the singular control law, more suitable and straightforward. In \cite{liang2025reinforcement}, the deterministic singular control law is updated by the iteration of regions using the associated q-functions. Many applications allow us to deduce some structured control laws, making policy-gradient updates on structural parameters more direct than region iterations. For example, optimal policies often reduce to a single barrier in dividend problems or two barriers in dividend and capital injection problems. Therefore, the goal of this work is to develop the model-free policy gradient approach for some classes of singular control problems, which cover both one-sided and two-sided singular controls. Moreover, our problem formulation accommodates absorbing and reflecting boundaries, and allows multiple no-action and intervention regions. Our approach and algorithm can be regarded as a new extension of the deterministic policy gradient approach in \cite{cheng2025deterministic} from regular controls to singular controls in the setting of one-dimensional state process. 

The main contributions of this work are as follows.

First, to the best of our knowledge, this is the first study of continuous-time policy gradient RL for general singular control problems with one-dimensional state process. The policy in the context is formulated as the singular control law, which plays a role analogous to the feedback policy of regular control. Our framework is general enough to cover many financial applications of broad interest (see Remark \ref{remark_app} for listed examples), accommodating both one-sided and two-sided singular controls with absorbing and reflecting boundaries, as well as multi-barrier policy structures.

Second, we establish both PDE and probabilistic characterizations of the policy gradient with respect to singular control law under mixed reflecting and absorbing boundaries. Handling both reflection and absorbing boundaries simultaneously leads to mathematical subtleties in boundary regularity and boundary conditions. It turns out that the policy gradient is continuous across reflection boundaries governed by Neumann boundary conditions, yet discontinuous across absorbing boundaries governed by Dirichlet boundary conditions. We give two probabilistic representations with distinct implications: the first connects policy gradient optimality to matching superior smooth-fit conditions at the boundaries, while the second is reformulated via the q-functions for singular control defined in \cite{liang2025reinforcement}. This q-function representation is essential to our RL design, which enables learning the policy gradient. Moreover, the q-function representation has no zero-order q-function terms for problems without absorbing boundaries, which simplifies critic learning compared with the q-learning methods in \cite{liang2025reinforcement}.

Finally, we develop policy gradient RL algorithms and illustrate their broad applicability through two distinct classes of applications. Specifically, the first example is a finite-horizon two-sided dividend and capital injection problem with two pure reflection barriers, while the second investigates an infinite-horizon one-sided dividend/harvesting problem from \cite{junca2024optimal} with multiple barriers of both reflection and absorbing types. The numerical results demonstrate the effectiveness and efficiency of our RL theories and algorithms.

The rest of the paper is organized as follows. Section \ref{Sec_model} introduces the model formulation and the singular control law as the policy to parameterize and learn. Section \ref{Sec_repre} is devoted to the main theoretical results of this paper, including the PDE characterization, two probabilistic representations, and a martingale characterization theorem.  Section \ref{Sec_alg_example} applies the theories to two different classes of applications with algorithm design and numerical performance.

\section{Problem Formulation and Singular Control Law}
\label{Sec_model}

\subsection{Problem formulation}
Let $(\Omega,\mathcal{F},\{\mathcal{F}_{t}\}_{t\in [0,T]}, \mathbb{P})$ be a filtered probability space satisfying the usual conditions, on which $\{B_{t}\}_{t\in [0,T]}$ is a standard one-dimensional Brownian motion.

For a given time horizon $T$, we consider a finite-horizon singular control problem with one-dimensional state process and two singular controls acting in opposite directions, where the objective is to minimize
\begin{equation}
\label{object_xi}
\begin{aligned}
J(x,t;\xi):=&\mathbb{E}_{x,t}\bigg[\int_{t}^{\tau}e^{-\beta(r-t)}H(X^{\xi}_{r},r)dr+\int_{t}^{\tau}e^{-\beta(r-t)}c^{+}(X^{\xi}_{r},r)\circ d\xi^{+}_{r}\\&+\int_{t}^{\tau}e^{-\beta(r-t)}c^{-}(X^{\xi}_{r},r)\circ d\xi^{-}_{r}+e^{-\beta(\tau-t)}F(X^{\xi}_{\tau})1_{\tau= T}\bigg],\quad \forall (x,t)\in Q,
\end{aligned}
\end{equation}
where $\xi=(\xi^{+},\xi^{-})$ denotes the pair of opposite singular controls; $Q:=Q_{x}\times[0,T]$ is the solvency region and $Q^{sc}:=Q^{sc}_{x}\times[0,T]$ is the state constraint region (see (b) of Definition \ref{ad_and_op}) with $Q_{x}$ and $Q^{sc}_{x}$ being closed intervals satisfying $Q^{sc}_{x}\subset Q_{x}\subset\mathbb{R}$;
\begin{equation}
\label{tau}
\tau:=\inf\big\{r\in[t,T]\bigm|X^{\xi}_{r-}\notin int(Q_{x})\ \text{or } X^{\xi}_{r}\notin int(Q_{x})\big\}\wedge T
\end{equation}
is the truncated exit time; the given continuous functions $H(\cdot,\cdot)$, $F(\cdot)$, and $c^{\pm}(\cdot,\cdot)$ denote the running cost function, terminal cost function, and control cost/reward functions, respectively. We assume $\xi^{+}$ and $\xi^{-}$ cannot increase simultaneously, and the integral with respect to $d\xi^{\pm}$ is defined by
\begin{equation*}
\int_{t}^{\tau}\varphi(X^{\xi}_{r},r)\circ d\xi^{\pm}_{r}:=\int_{t}^{\tau}\varphi(X^{\xi}_{r},r) d(\xi^{\pm})^{c}_{r}+\sum\limits_{r\in[t,\tau]}\int_{0}^{\Delta\xi^{\pm}_{r}}\varphi(X^{\xi}_{r-}\pm u,r)du,
\end{equation*}
where setting $\tau=T$ implies that terminal jumps are allowed.

The controlled state process under $\xi=(\xi^{+},\xi^{-})$ follows the SDE
\begin{equation}
\label{dynamic_xi}
\begin{cases}
dX^{\xi}_{r}=\mu(X^{\xi}_{r},r)dr+\sigma(X^{\xi}_{r},r)dB_{r}+d\xi^{+}_{r}-d\xi^{-}_{r},\quad \forall r\in[t,\tau],\\
X^{\xi}_{t-}=x.
\end{cases}
\end{equation}

\begin{remark}
The case $Q^{sc}_{x}=Q_{x}=\mathbb{R}$ corresponds to a problem with no exogenously imposed absorbing boundary or reflection boundary; the case $Q^{sc}_{x}\subsetneq Q_{x}=\mathbb{R}$ corresponds to a problem with exogenously imposed reflection boundaries such as constraining capital injection at zero wealth; the case $Q^{sc}_{x}=Q_{x}\subsetneq \mathbb{R}$ corresponds to a problem with exogenously imposed absorbing boundaries such as bankruptcy at zero wealth. For concrete examples, see the next remark.
\end{remark}

\begin{remark}
\label{remark_app}
The formulation (\ref{object_xi}) can accommodate at least three cases of financial applications:
\begin{itemize}
\item Dividend and capital injection problem with mandatory injection at zero wealth: $Q^{sc}_{x}=[0,+\infty)$ and $Q_{x}=\mathbb{R}$; $\xi^{+}$ and $\xi^{-}$ denote the cumulative capital injection and dividend, respectively; the cost/reward functions are $H\equiv 0$, $c^{-}\equiv-\frac{1}{1+\delta_d}$, $c^{+}\equiv \frac{1}{1-\delta_{c}}$ with $\delta_{d}\in[0,+\infty)$ and $\delta_{c}\in[0,1)$ being the unit transaction costs for dividend and capital injection, while $-F(\cdot)$ is the terminal liquidation reward.
\item Dividend problem with bankruptcy: $Q^{sc}_{x}=Q_{x}=[0,+\infty)$; $\xi^{-}$ denotes the cumulative dividend; the cost/reward functions are $H\equiv 0$, $c^{-}\equiv-\frac{1}{1+\delta_d}$, $c^{+}\equiv +\infty$, where $c^{+}\equiv +\infty$ forces $\xi^{+}$ to remain constant (see Remark \ref{on_infi}), while $-F(\cdot)$ is the terminal liquidation reward.
\item Irreversible reinsurance problem:  $Q^{sc}_{x}=Q_{x}=\mathbb{R}$; $\xi^{-}$ denotes the cumulative reinsurance; $H(\cdot,\cdot)>0, F(\cdot)>0$ are the running cost and terminal cost functions, $c^{-}(\cdot,\cdot)>0$ is the marginal cost of reinsurance, and $c^{+}\equiv +\infty$.
\end{itemize}
\end{remark}

We only focus on (\ref{object_xi}) with initial  $x\in int(Q_{x})$. The definitions of admissible control and optimal control for Problem (\ref{object_xi}) are recalled as follows.
\begin{definition}
\label{ad_and_op}
A control $\xi=(\xi^{+},\xi^{-})$ is admissible for Problem (\ref{object_xi}) if the following conditions hold:\\
(a) $\xi^{\pm}$ is $\{\mathcal{F}_{r}\}_{r\in[t,T]}$-adapted, non-decreasing, and c\`adl\`ag, with $\xi^{\pm}_{t-}=0$. $\xi^{+}$ and $\xi^{-}$ cannot increase simultaneously, i.e., $d\xi^{+}\perp d\xi^{-}$ almost surely on $[t,T]$. \\
(b) The SDE (\ref{dynamic_xi}) has a unique strong solution $X^{\xi}$ on $[t,\tau]$, and $X_r^\xi\in Q_x^{sc}$ for $r\in[t,\tau]$ almost surely. Moreover, $(X^{\xi}_{\tau},\tau)$ must belong to $\partial Q$, and no control jump is allowed at $\tau$ if $X^\xi_{\tau-}\in\partial Q_x$.\\
(c) It holds that
\begin{equation*}
\mathbb{E}_{x,t}\int_{t}^{\tau}e^{-\beta(r-t)}|H(X^{\xi}_{r},r)|dr+\mathbb{E}_{x,t}\int_{t}^{\tau}e^{-\beta(r-t)}|c^{\pm}(X^{\xi}_{r},r)|\circ d\xi^{\pm}_{r}+\mathbb{E}_{x,t}|F(X^{\xi}_{\tau})|1_{\{\tau=T\}}<+\infty.
\end{equation*}
Denote the set of all admissible controls for Problem (\ref{object_xi}) by $\mathcal{A}_{(x,t)}$. An admissible  control $\hat{\xi}=(\hat{\xi}^{+},\hat{\xi}^{-})$ is an optimal  control if
\begin{equation*}
J(x,t;\hat{\xi})=\inf\limits_{\xi\in\mathcal{A}_{(x,t)}}J(x,t;\xi).
\end{equation*}
\end{definition}

\begin{remark}
\label{on_infi}
It is immediate from Definition \ref{ad_and_op} that if $c^{+}\equiv+\infty$, a control $\xi=(\xi^{+},\xi^{-})$ can be admissible only when $\xi^{+}$ remains constant on $[t-,\tau]$.
\end{remark}

\subsection{Singular control law}

As in \cite{liang2025reinforcement}, the singular control law is naturally the policy to learn in singular control problems. This subsection extends the notion of singular control law to the general case, allowing two singular controls of opposite directions.

Recalling the classical optimal singular dividend and capital injection problems, it holds that, under some common settings and mild conditions, Problem (\ref{object_xi}) has a Skorokhod-reflection type optimal control $\hat{\xi}$, which is generated by a no-action region $W$, an injection region $P_{+}$, and a dividend region $P_{-}$. This leads to the following definition.

\begin{definition}[singular control law]
\label{adl}
(1) A singular control law $\Xi=(W^{\Xi},P^{\Xi}_{+},P^{\Xi}_{-})$ for Problem (\ref{object_xi}) is a partition of the solvency region $Q$ with $W^{\Xi}\subset Q^{sc}$ relatively open and $P^{\Xi}_{+},P^{\Xi}_{-}$ relatively closed in $Q$. The sub-regions $W^{\Xi},P^{\Xi}_{+},P^{\Xi}_{-}$ denote the no-action region and two intervening regions for $\xi^{+}$ and $\xi^{-}$, respectively. \\
(2) A singular control law $\Xi$ is admissible if for any initial $(x,t)\in Q$, the  Skorokhod reflection problem
\begin{equation}
\label{skoro}
\begin{cases}
dX^{\Xi}_{r}=\mu(X^{\Xi}_{r},r)dr+\sigma(X^{\Xi}_{r},r)dB_{r}+d(\xi^{\Xi})^{+}_{r}-d(\xi^{\Xi})^{-}_{r},\quad \forall r\in[t,\tau],\\
(X^{\Xi}_{r},r)\in \overline{W^{\Xi}},\quad \forall r\in[t,\tau],\\
(\xi^{\Xi})^{+}_{r}=(\xi^{\Xi})^{+}_{t-}+\int_{t}^{r}1_{\{(X^{\Xi}_{r'},r')\in P^{\Xi}_{+}\}}\circ d(\xi^{\Xi})^{+}_{r'},\quad \forall r\in[t,\tau],\\
(\xi^{\Xi})^{-}_{r}=(\xi^{\Xi})^{-}_{t-}+\int_{t}^{r}1_{\{(X^{\Xi}_{r'},r')\in P^{\Xi}_{-}\}}\circ d(\xi^{\Xi})^{-}_{r'},\quad \forall r\in[t,\tau],\\
X^{\Xi}_{t-}=x,\qquad (\xi^{\Xi})^{+}_{t-}=(\xi^{\Xi})^{-}_{t-}=0,
\end{cases}
\end{equation}
where $\tau$ is defined in (\ref{tau}) with $X^{\xi}$ replaced by $X^{\Xi}$, admits a unique strong solution $(X^{\Xi},\xi^{\Xi})$ on $[t,\tau]$, and $\xi^{\Xi}$ is admissible as in Definition \ref{ad_and_op}.

Moreover, we call $\xi^{\Xi}$ the singular control generated by $\Xi$ at $(x,t)$.
\end{definition}

\begin{remark}
The definition implies the following three properties for admissible singular control law:\\
(1) $Q\setminus Q^{sc}$ must be contained in $P^{\Xi}_{+}\bigcup P^{\Xi}_{-}$.\\
(2) Since $P^{\Xi}_{+}$ and $P^{\Xi}_{-}$ are disjoint and closed in $Q$, they cannot share any boundary point in $Q$.\\
(3) If $c^{+}\equiv+\infty$, then admissibility requires $(\xi^{\Xi})^{+}\equiv0$. In this case, whenever compatible with the state constraint, we can restrict attention to singular control laws with $W^{\Xi}$ and $P^{\Xi}_{-}$ only.
\end{remark}

We impose the following basic assumption for our further analysis.
\begin{assumption}
\label{ass_1}
Assume that there exists an admissible singular control law $\hat{\Xi}$ such that the control $\xi^{\hat{\Xi}}$ generated by $\hat{\Xi}$ at $(x,t)$ is an optimal singular control for Problem (\ref{object_xi}). Moreover, we assume the singular control generated by the singular control law with no-action region equaling the whole $Q^{sc}$ is admissible under Definitions \ref{ad_and_op}.
\end{assumption}

Under Assumption \ref{ass_1}, to find an optimal singular control, it suffices to minimize $J(x,t;\Xi):=J(x,t;\xi^{\Xi})$ over all admissible singular control laws. To facilitate the policy gradient approach, we first parameterize the singular control law $\Xi$ by $\Xi^{\theta}$ for some $\theta\in\Theta\subseteq\mathbb{R}^{m}$ and iterate the parameter $\theta\in\Theta$ along the negative policy gradient direction. 

We impose the following admissibility and regularity assumptions for the parameterization.
\begin{assumption}
\label{ass_2}
Assume for any $\theta\in\Theta$, the singular control law $\Xi^{\theta}$ is admissible. Moreover, for any $\theta\in\Theta$, the boundaries $\partial P_+^{\Xi^\theta}$ and $\partial P_-^{\Xi^\theta}$ in the interior of $Q$ are locally representable in the form $x=\Gamma(t\mid\theta)$, where
$\Gamma\in C^1(\mathcal T_{loc}\times\Theta_{loc})$ and $|\frac{\partial}{\partial t}\Gamma(t|\theta)|<\infty$. 
Here, $\mathcal T_{loc}$ and $\Theta_{loc}$ denote some suitable neighborhoods of the corresponding time and parameter values, respectively. Moreover, we define
\begin{equation}
\label{Gtheta}
G(x,t;\theta):=\nabla_{\theta}\Gamma(t|\theta),
\end{equation}
and assume that $G(x,t;\theta)\neq 0$ for any $(x,t)\in (\partial P_+^{\Xi^\theta}\bigcup\partial P_-^{\Xi^\theta})\bigcap int(Q)$.
\end{assumption}

Under Assumption \ref{ass_2}, we can classify the boundaries in terms of whether Skorokhod reflection can happen; see the next definition.

\begin{definition}
We classify the boundaries in $\partial P_+^{\Xi^\theta}$ and $\partial P_-^{\Xi^\theta}$ in the interior of $Q$ into two major classes and an exception class:\\
(1) For $(x,t)\in \partial P_+^{\Xi^\theta}\bigcup\partial P_-^{\Xi^\theta}\setminus\partial Q$, if $(x-\epsilon,t)\in P^{\Xi^{\theta}}_{+}$ or $(x+\epsilon,t)\in P^{\Xi^{\theta}}_{-}$ for $\epsilon$ sufficiently small, we write $(x,t)\in \mathcal{S}^{\theta}_{ref}$, which belongs to the reflection boundary.\\
(2) For $(x,t)\in \partial P_+^{\Xi^\theta}\bigcup\partial P_-^{\Xi^\theta}\setminus\partial Q$, if $(x+\epsilon,t)\in P^{\Xi^{\theta}}_{+}$ or $(x-\epsilon,t)\in P^{\Xi^{\theta}}_{-}$ for $\epsilon$ sufficiently small, we write $(x,t)\in \mathcal{S}^{\theta}_{abs}$, which belongs to the absorbing boundary.\\
(3) For $(x,t)\in \partial P_+^{\Xi^\theta}\bigcup\partial P_-^{\Xi^\theta}\setminus\partial Q$, if $(x\pm \epsilon,t)\in W^{\Xi^{\theta}}$ for $\epsilon$ sufficiently small, we write $(x,t)\in\mathcal{E}^{\theta}$, which belongs to the corner points, or equivalently the intersection of $\mathcal{S}^{\theta}_{ref}$ and $\mathcal{S}^{\theta}_{abs}$.
\end{definition}

\begin{figure}[h]
\centering
\includegraphics[width=0.5\linewidth, height=1\textheight, keepaspectratio]{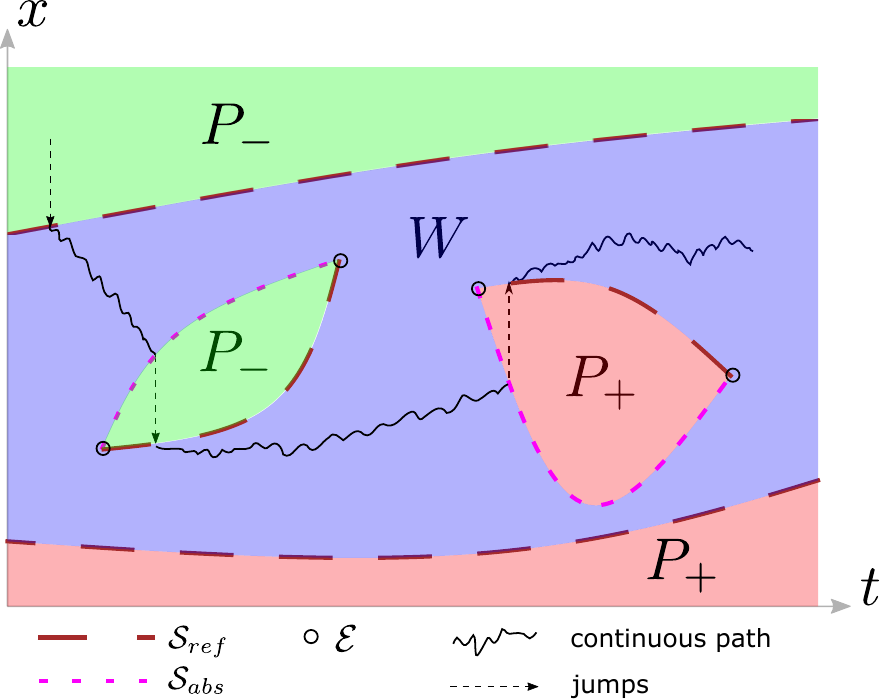}
\caption{An illustration of the classification of regions and boundaries with an example trajectory.}
\label{gen_illu}
\end{figure}

In general context, we denote $\mathcal{S}_{ref},\mathcal{S}_{abs},\mathcal{E}$ as the corresponding boundaries for a singular control law. An illustration of the regions and boundaries is shown in Fig \ref{gen_illu}. In many common singular control problems, the optimal singular controls are generated by singular control laws with reflection boundaries $\mathcal{S}_{ref}$ only. 

We also introduce the following definition describing the immediate jumps under Skorokhod reflection (\ref{skoro}).
\begin{definition}
For any $(x,t)\in Q$, define the jump distances to the waiting region $W^{\Xi^{\theta}}$ by
\begin{align*}
&D^{\theta}_{+}(x,t)=\inf\{a>0|(x+a,t)\in W^{\Xi^{\theta}}\},\\
&D^{\theta}_{-}(x,t)=\inf\{a>0|(x-a,t)\in W^{\Xi^{\theta}}\},
\end{align*}
define the next state after the immediate jumps by
\begin{align*}
&N^{\theta}_{+}(x,t)=x+D^{\theta}_{+}(x,t),\\
&N^{\theta}_{-}(x,t)=x-D^{\theta}_{-}(x,t),\\
&N^{\theta}(x,t)=\begin{cases}
x, & \text{if } (x,t)\in W^{\Xi^{\theta}},\\
N^{\theta}_{+}(x,t), & \text{if } (x,t)\in P^{\Xi^{\theta}}_{+},\\
N^{\theta}_{-}(x,t), & \text{if } (x,t)\in P^{\Xi^{\theta}}_{-}.
\end{cases}
\end{align*}
\end{definition}

In the following sections, Assumptions \ref{ass_1} and \ref{ass_2} are enforced, and it is assumed that  $\mu, H, F, c^{\pm}$ in the model may be unknown. Our goal is to develop a model-free policy gradient algorithm to learn the optimal singular control law.

\textbf{Notations:} In the following sections $(\xi^{\Xi^{\theta}})^{\pm,c},\Delta (\xi^{\Xi^{\theta}})^{\pm}$ denote the continuous and discrete parts of $(\xi^{\Xi^{\theta}})^{\pm}$. If some function $\varphi$ or its derivatives $\varphi_{x},\varphi_{xx}$ may not be continuous across the boundary $\mathcal{S}^{\theta}_{abs}$ or $\mathcal{S}^{\theta}_{ref}$, then we shall denote $\varphi^{W},\varphi^{W}_{x},\varphi^{W}_{xx}$ as the limits from $W^{\Xi^{\theta}}$, and $\varphi^{P},\varphi^{P}_{x},\varphi^{P}_{xx}$ as the limits from $P^{\Xi^{\theta}}_{+}$ or $P^{\Xi^{\theta}}_{-}$. We also write $\big[c+\varphi\big](x,t;\theta)=c(x,t)+\varphi(x,t;\theta)$ with arbitrary function $c(x,t)$ and $\varphi(x,t;\theta)$ for simplicity.

\section{Policy Gradient Representation for Singular Control Law}
\label{Sec_repre}

This section aims to derive the probabilistic representation for the policy gradient $\nabla_{\theta}J(x,t;\theta)\in\mathbb{R}^{m}$, and further establish the martingale characterization for RL implementation.

First, we impose the following regularity assumption. 
\begin{assumption}
\label{ass_3}
Assume that for any $\theta\in\Theta$, the value function $J(x,t;\theta)$ is regular enough in the sense that
\begin{equation*}
J(\cdot,\cdot;\theta)\in C^{2,1}(W^{\Xi^{\theta}})\bigcap C^{1,0}(int(P^{\Xi^{\theta}}_{+}))\bigcap C^{1,0}(int(P^{\Xi^{\theta}}_{-})),
\end{equation*}
$J_{x}$ is absolutely continuous across reflection boundaries $\mathcal{S}^{\theta}_{ref}$, $J$ is continuous across the absorbing boundaries $\mathcal{S}^{\theta}_{abs}$,
and 
\begin{equation*}
\mathbb{E}_{x,t}\int_{t}^{\tau}\big[e^{-\beta(r-t)}\sigma(X^{\xi}_{r},r)J_{x}(X^{\xi}_{r},r;\theta)\big]^{2}dr<\infty,\quad\forall\xi\in\mathcal{A}_{(x,t)}.
\end{equation*}
\end{assumption}

In some existing studies without $\mathcal{S}^{\theta}_{abs}$, the above regularity of the value function is natural; see Remark 2.14 and Proposition 2.15 in \cite{liang2025reinforcement}. Moreover, the value function is continuous across the absorbing boundaries, which satisfies Assumption \ref{ass_3}.

\subsection{PDE characterization of policy gradient}

First, the value function $J(x,t;\theta):=J(x,t;\Xi^{\theta})$ satisfies some PDEs with boundary conditions as stated in the next result.  
\begin{theorem}[PDEs for value functions]\label{pde_value}
Under Assumptions \ref{ass_2}$\sim$\ref{ass_3}, the function $J(x,t;\theta)$ satisfies
\begin{align}
&H(x,t)-\beta J(x,t;\theta)+\mathcal{A}J(x,t;\theta)=0,\quad \forall (x,t)\in W^{\Xi^{\theta}},\label{eq_W}\\
&c^{+}(x,t)+J_{x}(x,t;\theta)=0,\quad \forall (x,t)\in int(P^{\Xi^{\theta}}_{+}),\label{eq_P_p}\\
&c^{-}(x,t)-J_{x}(x,t;\theta)=0,\quad \forall (x,t)\in int(P^{\Xi^{\theta}}_{-}),\label{eq_P_n}\\
&J(x,T;\theta)=\tilde{F}(x;\theta):=F(N^{\theta}(x,T))+\int_{0}^{D^{\theta}_{+}(x,T)}\!\!\!\!\!c^{+}(x+u,T)du+\int_{0}^{D^{\theta}_{-}(x,T)}\!\!\!\!\!c^{-}(x-u,T)du,\label{ter_cond}\\
&J(x,t;\theta)=0,\quad\forall (x,t)\in\partial Q_{x}\times[0,T),\label{bou_cond}
\end{align}
where the infinitesimal operator $\mathcal{A}$ is defined by $\mathcal{A}\varphi(x,t)=\big[\varphi_{t}+\mu\varphi_{x}+\frac{1}{2}\sigma^{2}\varphi_{xx}\big](x,t)$ for any function $\varphi:Q\mapsto\mathbb{R}$. (Later, for vector-valued functions, $\mathcal{A}$ is defined to apply componentwise.)
\end{theorem}
\begin{proof}
The terminal and boundary conditions (\ref{ter_cond})$\sim$(\ref{bou_cond}) trivially hold. We only show the remaining three equations. 

{\bf Proof of (\ref{eq_P_p}) and (\ref{eq_P_n}) in the intervening regions:}

For any $(x,t)\in Q$, the Skorokhod reflection (\ref{skoro}) implies that
\begin{align*}
\Delta(\xi^{\Xi^{\theta}})^{\pm}_{t}=D^{\theta}_{\pm}(x,t),\ \text{a.s. and} \quad
X^{\Xi^{\theta}}_{t}=N^{\theta}(x,t),\ \text{a.s.}.
\end{align*}
As a result, for $(x,t)\in P^{\Xi^{\theta}}_{+}$,
\begin{equation}
J(x,t;\theta)=J(N^{\theta}_{+}(x,t),t;\theta)+\int_{0}^{D^{\theta}_{+}(x,t)}c^{+}(x+u,t)du
=J(N^{\theta}_{+}(x,t),t;\theta)+\int_{x}^{N^{\theta}_{+}(x,t)}c^{+}(u,t)du.\label{J_p}
\end{equation}
Noting that $(N^{\theta}_{+}(x,t),t)\in \mathcal{S}^{\theta}_{ref}$, which is locally $\{(x,t)|x=\Gamma(t|\theta)\}$ under Assumption \ref{ass_2}, it holds locally that $\frac{\partial}{\partial x}N^{\theta}_{+}(x,t)=0$ and $\frac{\partial}{\partial x}D^{\theta}_{+}(x,t)=-1$.

For $(x,t)\in int(P^{\Xi^{\theta}}_{+})$, differentiating both sides of (\ref{J_p}) with respect to $x$, we deduce that
\begin{equation*}
J_{x}(x,t;\theta)=-c^{+}(x,t),\quad \forall (x,t)\in int(P^{\Xi^{\theta}}_{+}).
\end{equation*}

The proof of (\ref{eq_P_n}) is similar. For $(x,t)\in P^{\Xi^{\theta}}_{-}$, we have
\begin{equation*}
J(x,t;\theta)=J(N^{\theta}_{-}(x,t),t;\theta)+\int_{N^{\theta}_{-}(x,t)}^{x}c^{-}(u,t)du.
\end{equation*}
One obtains (\ref{eq_P_n}) by differentiating the last formula with respect to $x$.

{\bf Proof of (\ref{eq_W}) in the no-action region:}

For any $(x,t)\in W^{\Xi^{\theta}}$, as $W^{\Xi^{\theta}}$ is open, there exists a compact set $\mathcal{K}$ in the interior of $W^{\Xi^{\theta}}$ such that $(x,t)\in\mathcal{K}$. Define $\tau_{\mathcal{K}}:=\inf\{r\ge t|(X_{r},r)\notin\mathcal{K}\}$. The Skorokhod reflection (\ref{skoro}) implies that $\xi_{r}=\xi_{t-}$ for any $r\le\tau_{\mathcal{K}}$, which leads to
\begin{equation*}
J(x,t;\theta)=\mathbb{E}_{x,t}\bigg[\int_{t}^{(t+h)\wedge\tau_{\mathcal{K}}}e^{-\beta(r-t)}H(X_{r},r)dr+e^{-\beta[(t+h)\wedge\tau_{\mathcal{K}}-t]}J(X_{(t+h)\wedge\tau_{\mathcal{K}}},(t+h)\wedge\tau_{\mathcal{K}};\theta)\bigg],
\end{equation*}
where $X$ is the uncontrolled process following
\begin{equation*}
\begin{cases}
dX_{r}=\mu(X_{r},r)dr+\sigma(X_{r},r)dB_{r},\quad \forall r\in[t,\tau],\\
X_{t}=x.
\end{cases}
\end{equation*}
Applying It\^{o}'s formula and taking expectations yields
\begin{equation}
\label{eq00}
0=\mathbb{E}_{x,t}\bigg\{\frac{1}{h}\int_{t}^{(t+h)\wedge\tau_{\mathcal{K}}}e^{-\beta(r-t)}\Big[H(X_{r},r)-\beta J(X_{r},r;\theta)+\mathcal{A}J(X_{r},r;\theta)\Big]dr\bigg\}.
\end{equation}
For any fixed $w\in\Omega$, it holds that $(t+h)\wedge\tau_{\mathcal{K}}(w)=t+h$ for $h$ sufficiently small, which implies 
\begin{equation*}
\lim\limits_{h\to0+}\frac{1}{h}\!\int_{t}^{(t+h)\wedge\tau_{\mathcal{K}}}\!\!\!\!\!\!\!e^{-\beta(r-t)}\Big[H(X_{r},r)\!-\!\beta J(X_{r},r;\theta)\!+\!\mathcal{A}J(X_{r},r;\theta)\Big]dr=H(x,t)\!-\!\beta J(x,t;\theta)\!+\!\mathcal{A}J(x,t;\theta),
\end{equation*}
almost surely. Assumption \ref{ass_3} ensures that $J\in C^{2,1}(\mathcal{K})$. Then, we can take $h\to0+$ in (\ref{eq00}) and use the dominated convergence theorem to obtain (\ref{eq_W}).
\end{proof}

\begin{remark}
The above result is the necessary condition for the value function, which is different from Theorem 2.13 in \cite{liang2025reinforcement} that serves as a sufficient condition. The difference is that one has to find the PDE for the value function when using the policy gradient, while one constructs the policies and verifies that the value functions converge to the optimal value function in q-learning.
\end{remark}

The next theorem offers the PDE characterization of the policy gradient.

\begin{theorem}[PDEs for policy gradient]
\label{pde_pg}
Under Assumptions \ref{ass_2}$\sim$\ref{ass_3}, assume in addition that $J(x,t;\theta)$ as a function of $(x,t,\theta)\in Q\times\Theta$ is in $C^{2,1,1}(\mathcal{W})\bigcap C^{1,0,1}(\mathcal{P}_{+})\bigcap C^{1,0,1}(\mathcal{P}_{-})$ where
\begin{align*}
&\mathcal{W}:=\{(x,t,\theta)\in Q\times\Theta|(x,t)\in W^{\Xi^{\theta}}\},\\
&\mathcal{P}_{\pm}:=\{(x,t,\theta)\in Q\times\Theta|(x,t)\in int(P^{\Xi^{\theta}}_{\pm})\},
\end{align*}
and that the relevant derivatives admit continuous one-sided extensions to the corresponding smooth boundaries. Denote the policy gradient by $f(x,t;\theta):=\nabla_{\theta}J(x,t;\theta)$. Then $f(x,t;\theta)$ satisfies
\begin{align}
&-\beta f(x,t;\theta)+\mathcal{A}f(x,t;\theta)=0,\quad \forall (x,t)\in W^{\Xi^{\theta}},\label{eq_g_W}\\
&f^{W}_{x}(x, t; \theta) = \big[ \mp c^{\pm}_{x}(x, t) -J^{W}_{xx}(x, t; \theta) \big] G(x,t;\theta),\quad\forall (x,t)\in \partial P^{\Xi^{\theta}}_{\pm}\bigcap\mathcal{S}^{\theta}_{ref},\label{eq_g_pW_ref}\\
&f^{W}(x, t; \theta) =f^{P}(x, t; \theta)+\big[\mp c^{\pm}(x,t)-J^{W}_{x}(x,t;\theta)\big]G(x,t;\theta) ,\quad\forall (x,t)\in \partial P^{\Xi^{\theta}}_{\pm}\bigcap\mathcal{S}^{\theta}_{abs},\label{eq_g_pW_non}\\
&f_{x}(x,t;\theta)=0,\quad \forall (x,t)\in int(P^{\Xi^{\theta}}_{+})\bigcup int(P^{\Xi^{\theta}}_{-}),\label{eq_g_P},\\
&f(x,T;\theta)=\nabla_{\theta}\tilde{F}(x;\theta),\label{eq_g_ter}\\
&f(x,t;\theta)=0,\quad\forall (x,t)\in\partial Q_{x}\times[0,T),\label{eq_g_bou}
\end{align}
where $G(\cdot,\cdot;\cdot)$ is defined in (\ref{Gtheta}).
\end{theorem}
\begin{proof}
The equations (\ref{eq_g_W}),(\ref{eq_g_P}), (\ref{eq_g_ter}), and (\ref{eq_g_bou}) are directly obtained by differentiating the corresponding equations of $J(x,t;\theta)$ in Theorem \ref{pde_value} with respect to $\theta$. It remains to prove the Neumann-type boundary condition (\ref{eq_g_pW_ref}) on $\mathcal{S}^{\theta}_{ref}$ and the Dirichlet-type boundary condition (\ref{eq_g_pW_non}) on $\mathcal{S}^{\theta}_{abs}$.

First, consider a point $(x,t)$ belonging to the reflection boundary $\mathcal{S}^{\theta}_{ref}$. Without loss of generality, we only prove the case $(x,t)\in \partial P^{\Xi^{\theta}}_{+}$, and the $\partial P^{\Xi^{\theta}}_{-}$ case is similar and omitted. 

For the case $(x,t)\in \partial P^{\Xi^{\theta}}_{+}\bigcap\mathcal{S}^{\theta}_{ref}$, it holds that $(x+\epsilon,t)\in W^{\Xi^{\theta}}$ for sufficiently small $\epsilon>0$ (see Fig \ref{gen_illu}). Under Assumption \ref{ass_2}, this reflection boundary can be locally written as $x=\Gamma(t|\theta)$. Under Assumption \ref{ass_3}, it holds that $J(x,t;\theta)$ is $C^{1}$ in $x$ across this local  boundary $x=\Gamma(t|\theta)$, which yields
\begin{equation*}
J^{W}_{x}(\Gamma(t|\theta),t;\theta)+c^{+}(\Gamma(t|\theta),t)=J^{P}_{x}(\Gamma(t|\theta),t;\theta)+c^{+}(\Gamma(t|\theta),t)=0.
\end{equation*}
Differentiating the above formula with respect to $\theta$, we obtain that
\begin{equation*}
J^{W}_{xx}(\Gamma(t|\theta),t;\theta)\nabla_{\theta}\Gamma(t|\theta)+f^{W}_{x}(\Gamma(t|\theta),t;\theta)+c^{+}_{x}(\Gamma(t|\theta),t)\nabla_{\theta}\Gamma(t|\theta)=0,
\end{equation*}
which yields (\ref{eq_g_pW_ref}) under $(x,t)\in P^{\Xi^{\theta}}_{+}$.

Now consider $(x,t)$ belonging to the absorbing boundary $\mathcal{S}^{\theta}_{abs}$ and we prove (\ref{eq_g_pW_non}). Still, we only prove the case $(x,t)\in P^{\Xi^{\theta}}_{+}$, and the other case is similar.

For the case $(x,t)\in P^{\Xi^{\theta}}_{+}\bigcap \mathcal{S}^{\theta}_{abs}$, it holds that $(x-\epsilon,t)\in W^{\Xi^{\theta}}$ for sufficiently small $\epsilon>0$ (see Fig \ref{gen_illu}). Under Assumption \ref{ass_2}, this absorbing boundary can be locally written as $x=\Gamma(t|\theta)$. Under Assumption \ref{ass_3}, it holds that $J(x,t;\theta)$ is $C^{0}$ in $x$ across this local  boundary $x=\Gamma(t|\theta)$, which yields
\begin{equation*}
J^{W}(\Gamma(t|\theta),t;\theta)=J^{P}(\Gamma(t|\theta),t;\theta).
\end{equation*}
Differentiating the above formula with respect to $\theta$, we obtain that
\begin{align*}
J^{W}_{x}(\Gamma(t|\theta),t;\theta)\nabla_{\theta}\Gamma(t|\theta)+f^{W}(\Gamma(t|\theta),t;\theta)=&J^{P}_{x}(\Gamma(t|\theta),t;\theta)\nabla_{\theta}\Gamma(t|\theta)+f^{P}(\Gamma(t|\theta),t;\theta)\\
=&-c^{+}(\Gamma(t|\theta),t)\nabla_{\theta}\Gamma(t|\theta)+f^{P}(\Gamma(t|\theta),t;\theta)
\end{align*}
which yields (\ref{eq_g_pW_non}) under $(x,t)\in P^{\Xi^{\theta}}_{+}$.
\end{proof}

From the above theorem, the policy gradient $f(x,t;\theta)$ satisfies a PDE in $W^{\Xi^{\theta}}$ with Neumann boundary conditions at $\mathcal{S}^{\theta}_{ref}$ and Dirichlet boundary conditions at $\mathcal{S}^{\theta}_{abs}$. The policy gradient is only $C^{0}$ across the $\mathcal{S}^{\theta}_{ref}$ and even not $C^{0}$ across $\mathcal{S}^{\theta}_{abs}$, implying that the regularity is one order weaker than that of the value function $J(x,t;\theta)$.

\subsection{Probabilistic representation of policy gradient}

We can further deduce the probabilistic representation for the policy gradient using the PDEs in Theorem \ref{pde_pg}.

\begin{theorem}[Probabilistic representation for policy gradient]
\label{present_pg}
Under all assumptions in Theorem \ref{pde_pg}, assume:\\
(i) the integrability condition 
\begin{align*}
&\mathbb{E}_{x,t}\Big[
e^{-\beta(\tau-t)}
\big\Vert\nabla_{\theta}\tilde{F}
(X^{\Xi^{\theta}}_{\tau};\theta)\big\Vert
1_{\{\tau=T\}}\Big]<+\infty,\\
&\mathbb{E}_{x,t}\int_{t}^{\tau}e^{-\beta (r-t)}\Big\Vert\big[(\mp c^{\pm}_{x}-J^{W}_{xx})G\big](X^{\Xi^{\theta}}_{r},r;\theta)\Big\Vert  d(\xi^{\Xi^{\theta}})^{\pm,c}_{r}<+\infty,\\
&\mathbb{E}_{x,t}\sum_{r\in[t,\tau]}e^{-\beta(r-t)}\Big\Vert\big[(\mp c^\pm-J_x^W)G\big](X^{\Xi^\theta}_{r-},r;\theta)\Big\Vert1_{\{\Delta(\xi^{\Xi^\theta})^\pm_r>0\}}<\infty;
\end{align*}
(ii) the square integrability condition $\mathbb{E}_{x,t}\int_{t}^{\tau} e^{-2\beta(r-t)} \big\Vert f_x(X^{\Xi^{\theta}}_r, r; \theta)\big\Vert^{2} \sigma^{2}(X^{\Xi^{\theta}}_r, r) dr  < \infty$;\\
(iii) $\xi^{\Xi^\theta}$ has at most finitely many jumps on $[t,\tau]$ almost surely;\\
then the policy gradient $f(x,t;\theta)$ has the probabilistic representation:\\
\begin{equation}
\label{pr_g}
\begin{aligned}
&\begin{aligned}
f(x,t;\theta)
=
&\mathbb{E}_{x,t}\bigg[e^{-\beta(\tau-t)}\nabla_{\theta}\tilde{F}(X^{\Xi^{\theta}}_{\tau};\theta)1_{\{\tau=T\}}+\int_{t}^{\tau}e^{-\beta(r-t)}\big[ (c^{+}_{x}+J^{W}_{xx})G \big](X^{\Xi^{\theta}}_{r},r;\theta)d(\xi^{\Xi^{\theta}})^{+,c}_{r}\\&+\int_{t}^{\tau}e^{-\beta(r-t)}\big[ (c^{-}_{x}-J^{W}_{xx})G \big](X^{\Xi^{\theta}}_{r},r;\theta)d(\xi^{\Xi^{\theta}})^{-,c}_{r}\\
&+\sum\limits_{r\in[t,\tau]}e^{-\beta (r-t)}\big[(-c^{+}-J^{W}_{x})G\big](X^{\Xi^{\theta}}_{r-},r;\theta)1_{\{\Delta(\xi^{\Xi^{\theta}})^{+}_{r}>0\}}\\
&+\sum\limits_{r\in[t,\tau]}e^{-\beta (r-t)}\big[(c^{-}-J^{W}_{x})G\big](X^{\Xi^{\theta}}_{r-},r;\theta)1_{\{\Delta(\xi^{\Xi^{\theta}})^{-}_{r}>0\}}\bigg],\quad \forall (x,t)\in \overline{W^{\Xi^{\theta}}},
\end{aligned}\\
&f(x,t;\theta)=f(N^{\theta}(x,t),t;\theta),\quad\forall(x,t)\notin \overline{W^{\Xi^{\theta}}},
\end{aligned}
\end{equation}
where the first expression for $f$ on $\partial W^{\Xi^{\theta}}$ may be discontinuous and should be understood as $f^{W}$.
\end{theorem}
\begin{proof}
Thanks to (\ref{eq_g_P}), we only need to prove the probabilistic representation for $(x,t)\in\overline{W^{\Xi^{\theta}}}$.

For $(x,t)\in\overline{W^{\Xi^{\theta}}}$, let $(X^{\Xi^{\theta}},\xi^{\Xi^{\theta}})$ be the solution to the Skorokhod reflection problem (\ref{skoro}). Iteratively define the jump times of $\xi^{\Xi^{\theta}}$ by
\begin{align*}
\tau_1&:=\inf\{r\in[t,\tau]:\Delta(\xi^{\Xi^\theta})_r^++\Delta(\xi^{\Xi^\theta})_r^->0\}\wedge\tau,\\
\tau_k&:=\inf\{r\in(\tau_{k-1},\tau]:\Delta(\xi^{\Xi^\theta})_r^++\Delta(\xi^{\Xi^\theta})_r^->0\}\wedge\tau.
\end{align*}
Denote the total number of jumps of a trajectory $w\in\Omega$ by $K=K(w)$, then $\tau_{k}$ is defined for $1\le k\le K+1$ with $\tau_{K+1}=\tau$. Then, all jump times of $\xi^{\Xi^{\theta}}$ are $\tau_{k},1\le k\le K$.

Denote $\tau_{0}:=t$. Applying It\^{o}'s formula componentwise on $(\tau_{k-1},\tau_{k})$ for all $1\le k\le K+1$, it holds that
\begin{align*}
&e^{-\beta \tau_{k}}f^{W}(X^{\Xi^{\theta}}_{\tau_{k}-},\tau_{k};\theta)-e^{-\beta \tau_{k-1}}f(X^{\Xi^{\theta}}_{\tau_{k-1}},\tau_{k-1};\theta)\\
=&\int_{\tau_{k-1}}^{\tau_{k}}e^{-\beta r}[-\beta f+\mathcal{A}f](X^{\Xi^{\theta}}_{r},r;\theta)dr+\int_{\tau_{k-1}}^{\tau_{k}}e^{-\beta r}[\sigma f_{x}](X^{\Xi^{\theta}}_{r},r;\theta)d B_{r}\\
&+\int_{\tau_{k-1}}^{\tau_{k}-}e^{-\beta r}f^{W}_{x}(X^{\Xi^{\theta}}_{r},r;\theta) d(\xi^{\Xi^{\theta}})^{+,c}_{r}-\int_{\tau_{k-1}}^{\tau_{k}-}e^{-\beta r}f^{W}_{x}(X^{\Xi^{\theta}}_{r},r;\theta) d(\xi^{\Xi^{\theta}})^{-,c}_{r},
\end{align*}
where the It\^{o} integral term has zero expectation due to the square integrability condition (ii). We emphasize that the pre-jump state $(X^{\Xi^{\theta}}_{\tau_{k}-},\tau_{k})\in\mathcal{S}_{abs}$ where $f$ is discontinuous, while the after-jump state $(X^{\Xi^{\theta}}_{\tau_{k}},\tau_{k})\in\mathcal{S}^{\theta}_{ref}$ where $f$ is continuous. Noting that there can only be continuous increase of $(\xi^{\Xi^{\theta}})^{\pm}$ on $(\tau_{k-1},\tau_{k})$ caused by reflection at $\mathcal{S}^{\theta}_{ref}$, using (\ref{eq_g_W}) and (\ref{eq_g_pW_ref}), we then have
\begin{equation}
\label{eq_cont}
\begin{aligned}
&e^{-\beta \tau_{k}}f^{W}(X^{\Xi^{\theta}}_{\tau_{k}-},\tau_{k};\theta)-e^{-\beta \tau_{k-1}}f(X^{\Xi^{\theta}}_{\tau_{k-1}},\tau_{k-1};\theta)\\
=&\int_{\tau_{k-1}}^{\tau_{k}}e^{-\beta r}[\sigma f_{x}](X^{\Xi^{\theta}}_{r},r;\theta)d B_{r}+\int_{\tau_{k-1}}^{\tau_{k}-}e^{-\beta r}\big[(- c^{+}_{x}-J^{W}_{xx})G\big](X^{\Xi^{\theta}}_{r},r;\theta) d(\xi^{\Xi^{\theta}})^{+,c}_{r}\\
&-\int_{\tau_{k-1}}^{\tau_{k}-}e^{-\beta r}\big[( c^{-}_{x}-J^{W}_{xx})G\big](X^{\Xi^{\theta}}_{r},r;\theta)d(\xi^{\Xi^{\theta}})^{-,c}_{r},\quad\forall 1\le k\le K+1.
\end{aligned}
\end{equation}
On the other hand, for $1\le k\le K$, applying (\ref{eq_g_P}) and (\ref{eq_g_pW_non}) to the jump at $\tau_{k}$ yields
\begin{equation}
\label{eq_jump}
\begin{aligned}
&e^{-\beta \tau_{k}}f(X^{\Xi^{\theta}}_{\tau_{k}},\tau_{k};\theta)-e^{-\beta \tau_{k}}f^{W}(X^{\Xi^{\theta}}_{\tau_{k}-},\tau_{k};\theta)\\
=&e^{-\beta \tau_{k}}f^{P}(X^{\Xi^{\theta}}_{\tau_{k}-},\tau_{k};\theta)-e^{-\beta \tau_{k}}f^{W}(X^{\Xi^{\theta}}_{\tau_{k}-},\tau_{k};\theta)\\
=&e^{-\beta \tau_{k}}\Big[\big(c^{+}+J^{W}_{x}\big)G\Big](X^{\Xi^{\theta}}_{\tau_{k}-},\tau_{k};\theta)1_{\Delta(\xi^{\Xi^{\theta}})^{+}_{\tau_{k}}>0}\\&+e^{-\beta \tau_{k}}\Big[\big(- c^{-}+J^{W}_{x}\big)G\Big](X^{\Xi^{\theta}}_{\tau_{k}-},\tau_{k};\theta)1_{\Delta(\xi^{\Xi^{\theta}})^{-}_{\tau_{k}}>0}.
\end{aligned}
\end{equation}

Summing (\ref{eq_cont}) for $1\le k\le K+1$ and (\ref{eq_jump}) for $1\le k\le K$, taking expectations, and using $\tau_{K+1}=\tau$ with (\ref{eq_g_ter})$\sim$(\ref{eq_g_bou}), we obtain (\ref{pr_g}). 
\end{proof}

\begin{remark}
Usually, when designing RL algorithms, the parameterization of $J$ is required to satisfy a specific terminal condition independent of $\theta$ in order to apply martingale characterization theorems such as Theorem \ref{th_Jq_mart}. Then $\tilde{F}$ would be independent of $\theta$, and the terminal term in (\ref{pr_g}) would vanish.
\end{remark}

We readily have the next corollary.
\begin{corollary}
The following two statements are equivalent:\\
(a) the superior smooth-fit conditions hold that
\begin{align*}
&J^{W}_{xx}(x,t;\theta)=J^{P}_{xx}(x,t;\theta),\quad\forall (x,t)\in \mathcal{S}^{\theta}_{ref},\\
&J^{W}_{x}(x,t;\theta)=J^{P}_{x}(x,t;\theta),\quad\forall (x,t)\in \mathcal{S}^{\theta}_{abs},
\end{align*}
(b) the policy gradient $f(x,t;\theta)$ equals zero for all $(x,t)\in Q$.
\end{corollary}
\begin{proof}
{\bf Proof of (a)$\Rightarrow$(b):}

Under the superior smooth-fit condition, we have
\begin{align*}
&c_{x}^{\pm}(x,t)\pm J^{W}_{xx}(x,t;\theta)=c_{x}^{\pm}(x,t)\pm J^{P}_{xx}(x,t;\theta)=0,\quad\forall (x,t)\in \partial P^{\Xi^{\theta}}_{\pm}\bigcap\mathcal{S}^{\theta}_{ref},\\
&c^{\pm}(x,t)\pm J^{W}_{x}(x,t;\theta)=c^{\pm}(x,t)\pm J^{P}_{x}(x,t;\theta)=0,\quad\forall (x,t)\in \partial P^{\Xi^{\theta}}_{\pm}\bigcap\mathcal{S}^{\theta}_{abs}.
\end{align*}
Then, the conclusion follows from (\ref{pr_g}) 

{\bf Proof of (b)$\Rightarrow$(a):}
If $f(x,t;\theta)\equiv0$ for all $(x,t)\in Q$, then $f^{W}_{x}(x,t;\theta)=0$ in (\ref{eq_g_pW_ref}) and $f^{W}(x,t;\theta)=f^{P}(x,t;\theta)$ in (\ref{eq_g_pW_non}). With Assumption \ref{ass_2} that $G(x,t;\theta)\neq 0$, the conclusion follows.
\end{proof}

The conclusion of this corollary is consistent with the $C^{2}$ superior smooth-fit conditions commonly used to characterize optimal reflection boundaries in singular control problems.

The probabilistic representation (\ref{pr_g}) can be rewritten using the q-functions for singular control, which are first introduced in \cite{liang2025reinforcement}.
\begin{proposition}
\label{prop_pg_q}
Under the assumptions of Theorem
\ref{present_pg}, assume additionally that $\sigma^2(x,t)>0$ on $\mathcal{S}^{\theta}_{ref}$, and that $J\in C^{2,1}(int(P^{\Xi^{\theta}}_{+}))\bigcap C^{2,1}(int(P^{\Xi^{\theta}}_{-}))$ with the relevant derivatives admitting continuous one-sided extensions to the corresponding reflection boundaries. Let us introduce the q-functions
\begin{align*}
&q^{\pm}_{0}(x,t;\theta):=c^{\pm}(x,t)\pm J_{x}(x,t;\theta),\\
&q_{1}(x,t;\theta):=H(x,t)-\beta J(x,t;\theta)+\mathcal{A}J(x,t;\theta).
\end{align*}
Then, the policy gradient given in (\ref{pr_g}) can be equivalently presented by
\begin{equation}
\label{pr_g_q}
\begin{aligned}
&\begin{aligned}
f(x,t;\theta)
=
&\mathbb{E}_{x,t}\bigg\{e^{-\beta(\tau-t)}\nabla_{\theta}\tilde{F}(X^{\Xi^{\theta}}_{\tau};\theta)1_{\{\tau=T\}}+\int_{t}^{\tau}\!\!e^{-\beta(r-t)}\big[\frac{2}{\sigma^{2}}q^{P}_{1}G\big](X^{\Xi^{\theta}}_{r},r;\theta)\big[d(\xi^{\Xi^{\theta}})^{-,c}_{r}\!-d(\xi^{\Xi^{\theta}})^{+,c}_{r}\big]\\
&\begin{aligned}+\sum\limits_{r\in[t,\tau]}e^{-\beta (r-t)}\Big[&\big[(q_{0}^{-})^{W}G\big](X^{\Xi^{\theta}}_{r-},r;\theta)1_{\{\Delta(\xi^{\Xi^{\theta}})^{-}_{r}>0\}}\\&-\big[(q_{0}^{+})^{W}G\big](X^{\Xi^{\theta}}_{r-},r;\theta)1_{\{\Delta(\xi^{\Xi^{\theta}})^{+}_{r}>0\}}\Big]\bigg\},\quad\forall(x,t)\in \overline{W^{\Xi^{\theta}}},
\end{aligned}
\end{aligned}\\
&f(x,t;\theta)=f(N^{\theta}(x,t),t;\theta),\quad\forall(x,t)\notin \overline{W^{\Xi^{\theta}}}.
\end{aligned}
\end{equation}
\end{proposition}
\begin{proof}
For $(x,t)\in\mathcal{S}^{\theta}_{ref}$, by the first-order smooth fit, we have
\begin{align*}
q_{1}^{W}(x,t;\theta)=&H(x,t)-\beta J(x,t;\theta)+J^{W}_{t}(x,t;\theta)\\&+\mu(x,t)J_{x}(x,t;\theta)+\frac{1}{2}\sigma^{2}(x,t)J^{W}_{xx}(x,t;\theta),\\
q_{1}^{P}(x,t;\theta)=&H(x,t)-\beta J(x,t;\theta)+J_{t}^{P}(x,t;\theta)\\&+\mu(x,t)J_{x}(x,t;\theta)+\frac{1}{2}\sigma^{2}(x,t)J^{P}_{xx}(x,t;\theta).
\end{align*}
Subtracting the above two expressions and noting that $q_{1}^{W}(x,t;\theta)=0$, we obtain
\begin{align*}
q_{1}^{P}(x,t;\theta)=J^{P}_{t}(x,t;\theta)-J^{W}_{t}(x,t;\theta)+\frac{1}{2}\sigma^{2}(x,t)\big[J^{P}_{xx}(x,t;\theta)-J^{W}_{xx}(x,t;\theta)\big].
\end{align*}
Suppose the $\mathcal{S}^{\theta}_{ref}$ boundary is locally presented by $x=\Gamma(t|\theta)$, noting that $$\frac{\partial}{\partial t}J(\Gamma(t|\theta),t;\theta)=J_{x}(\Gamma(t|\theta)\pm,t;\theta)\frac{\partial}{\partial t}\Gamma(t|\theta)+J_{t}(\Gamma(t|\theta)\pm,t;\theta),$$ 
we deduce that $J_{t}$ is continuous across the boundary. Then, it follows that
\begin{equation}
\label{q1_diff}
q^{P}_{1}(x,t;\theta)=\frac{1}{2}\sigma^{2}(x,t)\big[\mp c^{\pm}_{x}(x,t)-J^{W}_{xx}(x,t;\theta)\big], \quad\forall (x,t)\in\partial P^{\Xi^{\theta}}_{\pm}\bigcap\mathcal{S}^{\theta}_{ref}.
\end{equation}
On the other hand, for $(x,t)\in \mathcal{S}_{abs}$, we have
\begin{align*}
&(q^{\pm}_{0})^{W}(x,t;\theta)=c^{\pm}(x,t)\pm J^{W}_{x}(x,t;\theta),\\
&(q^{\pm}_{0})^{P}(x,t;\theta)=c^{\pm}(x,t)\pm J^{P}_{x}(x,t;\theta).
\end{align*}
Subtracting the above two expressions and noting that $(q^{\pm}_{0})^{P}(x,t;\theta)=0$, we obtain
\begin{equation}
\label{q0_diff}
(q^{\pm}_{0})^{W}(x,t;\theta)=\pm \big[J^{W}_{x}(x,t;\theta)-J^{P}_{x}(x,t;\theta)\big]=c^{\pm}(x,t)\pm J^{W}_{x}(x,t;\theta),\quad\forall (x,t)\in \partial P^{\Xi^{\theta}}_{\pm}\bigcap\mathcal{S}_{abs}.
\end{equation}
Plugging (\ref{q1_diff}) and (\ref{q0_diff}) into (\ref{pr_g}), we obtain (\ref{pr_g_q}).
\end{proof}

\subsection{Martingale characterization for policy gradient}

To end this section, we give the martingale characterization of the policy gradient based on (\ref{pr_g_q}), which will be useful later in algorithm design.

By the second relation for $(\overline{W^{\Xi^{\theta}}})^{c}$ in (\ref{pr_g_q}), one only needs to learn the policy gradient on $\overline{W^{\Xi^{\theta}}}$. The following theorem characterizes the policy gradient in $\overline {W^{\Xi^{\theta}}}$ via an auxiliary martingale.
\begin{theorem}
\label{mart_pg}
Under all conditions in Theorem \ref{present_pg} and Proposition \ref{prop_pg_q}, given $\sigma(\cdot,\cdot)$ and $\Xi^{\theta},\theta$ with the corresponding $q_{1}(\cdot,\cdot;\cdot),q^{\pm}_{0}(\cdot,\cdot;\cdot),G(\cdot,\cdot;\cdot)$, then an arbitrary function $\tilde{f}(\cdot,\cdot)$ defined on $\overline{W^{\Xi^{\theta}}}$ equals the policy gradient $f(\cdot,\cdot;\theta)$ on $\overline{W^{\Xi^{\theta}}}$ if and only if:\\
(i) The terminal condition holds that $\tilde{f}(x,T)=\nabla_{\theta}\tilde{F}(x;\theta)$ on $\overline{W^{\Xi^{\theta}}}$, and the boundary condition holds that $\tilde{f}(x,t)=0$ for $x\in\partial Q_{x}$.\\
(ii) For any initial $(x,t)\in \overline{W^{\Xi^{\theta}}}$, the process
\begin{equation}
\label{pg_mart}
M_{r-}:=\begin{cases}
e^{-\beta(r-t)}\tilde{f}(X^{\Xi^\theta}_{r-},r)+A_{r-},& r\leq\tau,\\
A_\tau,&r>\tau,
\end{cases}
\qquad r\in[t,T],
\end{equation}
is an $\mathbb{R}^{m}$-valued $\{\mathcal{F}_{r-}\}_{r\in[t,T]}$ martingale, where the process $A$ is defined by
\begin{align*}
A_r:=&\int_t^{r\wedge\tau}e^{-\beta(s-t)}\left[\frac{2}{\sigma^2}q_1^P G\right](X^{\Xi^\theta}_s,s;\theta)\big[d(\xi^{\Xi^\theta})^{-,c}_s-d(\xi^{\Xi^\theta})^{+,c}_s\big]\\
&+\sum_{s\in[t,r\wedge\tau]}e^{-\beta(s-t)}\Big[\big[(q_0^-)^W G\big](X^{\Xi^\theta}_{s-},s;\theta)1_{\{\Delta(\xi^{\Xi^\theta})^-_s>0\}}-\big[(q_0^+)^W G\big](X^{\Xi^\theta}_{s-},s;\theta)1_{\{\Delta(\xi^{\Xi^\theta})^+_s>0\}}\Big].
\end{align*}
with $A_{t-}:=0$ and $A_{r-}:=\lim\limits_{s\uparrow r}A_{s}$ for $r>t$ excluding the jump contribution at time $r$.
\end{theorem}
\begin{proof}
{\bf The proof of $\Rightarrow$:}
If $\tilde{f}$ equals the policy gradient, then clearly the terminal and the boundary conditions in (i) hold by Theorem \ref{pde_pg}. To prove the martingale property, using the probabilistic representation (\ref{pr_g_q}), we have
\begin{equation*}
e^{-\beta(r-t)}f(X^{\Xi^\theta}_{r-},r;\theta)=\mathbb{E}_{x,t}\big[e^{-\beta(\tau-t)}\nabla_{\theta}\tilde{F}(X^{\Xi^{\theta}}_{\tau};\theta)1_{\{\tau=T\}}+A_T-A_{r-}\mid\mathcal{F}_{r-}\big],\quad\forall r\le\tau,
\end{equation*}
which yields
\begin{equation*}
M_{r-}=\mathbb{E}_{x,t}\left[e^{-\beta(\tau-t)}\nabla_{\theta}\tilde{F}(X^{\Xi^{\theta}}_{\tau};\theta)1_{\{\tau=T\}}+A_T\mid\mathcal{F}_{r-}\right],\quad\forall r\le\tau.
\end{equation*}
The last relation also holds for $r>\tau$ because $A_T=A_\tau$ is $\mathcal{F}_{r-}$-measurable when $r>\tau$. Then, the integrability of $e^{-\beta(\tau-t)}\nabla_{\theta}\tilde{F}(X^{\Xi^{\theta}}_{\tau};\theta)1_{\{\tau=T\}}$ and $A_T$ implies the martingality of $M_{r-}$.

{\bf The proof of $\Leftarrow$:}
If (i) and (ii) hold, then the martingality in (ii) implies that $\tilde{f}(x,t)=M_{t-}=\mathbb{E}_{x,t}M_{T-}$. For $\tau=T$, we have $M_{T-}=e^{-\beta(T-t)}\nabla_{\theta}\tilde{F}(X^{\Xi^{\theta}}_{T-};\theta)+A_{T-}$ from (i). Comparing (\ref{pr_g_q}) at $t=T-$ and at $t=T$ yields 
\begin{equation*}
e^{-\beta(T-t)}
\nabla_{\theta}\tilde{F}
(X^{\Xi^\theta}_{T-};\theta)-e^{-\beta(T-t)}
\nabla_{\theta}\tilde{F}
(X^{\Xi^\theta}_{T};\theta)
=A_T-A_{T-}.
\end{equation*}
Then, it holds for $\tau=T$ that
\begin{equation*}
M_{T-}=e^{-\beta(T-t)}\nabla_{\theta}\tilde{F}(X^{\Xi^{\theta}}_{T-};\theta)+A_{T-}=e^{-\beta(T-t)}\nabla_{\theta}\tilde{F}(X^{\Xi^{\theta}}_{T};\theta)+A_{T}.
\end{equation*}
For $\tau<T$, we have $M_{T-}=A_\tau=A_T$. Then, for both $\tau<T$ and $\tau=T$, it holds that
\begin{equation*}
M_{T-}=e^{-\beta(\tau-t)}\nabla_{\theta}\tilde{F}(X^{\Xi^{\theta}}_{\tau};\theta)1_{\{\tau=T\}}+A_{T}.
\end{equation*}
Then, we have
\begin{equation*}
\tilde{f}(x,t)=M_{t-}=\mathbb{E}_{x,t}M_{T-}=\mathbb{E}_{x,t}\Big[e^{-\beta(\tau-t)}\nabla_{\theta}\tilde{F}(X^{\Xi^{\theta}}_{\tau};\theta)1_{\{\tau=T\}}+A_{T}\Big]=f^{W}(x,t;\theta),
\end{equation*}
and the proof is complete.
\end{proof}

\begin{remark}
\label{remark_no_q0}
If we have prior knowledge that there is no absorbing boundary in the interior of $Q$, such as our first example in Subsection \ref{sub_example1}, then the $q^{\pm}_{0}$ terms in (\ref{pr_g_q}) and (\ref{pg_mart}) vanish. The critic no longer needs to learn $q^{\pm}_{0}$, which is another advantage compared with the q-learning algorithm in \cite{liang2025reinforcement}.
\end{remark}

\section{Actor-Critic Policy Gradient Algorithms and Applications}
\label{Sec_alg_example}

This section aims to design some actor-critic algorithms based on the policy gradient representation. The algorithms are presented and illustrated in two classes of financial applications. 

Before we start, it is worth noting that the results in the previous sections for finite-horizon problems can be readily extended to infinite-horizon problems with some minor modifications. Especially, the terminal conditions such as (\ref{ter_cond}) and (\ref{eq_g_ter}) are dropped;  the transversality condition $\lim\limits_{T\to+\infty}\mathbb{E}_{x,t}e^{-\beta T}f(X^{\Xi^{\theta}}_{T},T;\theta)=0$ is additionally required in Theorem \ref{present_pg}; the terminal condition in Theorem \ref{mart_pg} is replaced with the transversality condition.

In all our algorithms, the critic possibly needs to evaluate the value function $J(x,t;\theta)$, the q-functions $q^{\pm}_{0}(x,t;\theta),q_{1}(x,t;\theta)$, as well as the policy gradient $f(x,t;\theta)$. The following theorem gives the simultaneous martingale characterization for $J$ and the q-functions $q^{\pm}_{0},q_{1}$ as a direction modification of Theorem 3.5 in \cite{liang2025reinforcement} for the two-sided singular control problem, whose proof is omitted.
\begin{theorem}
\label{th_Jq_mart}
Fix any policy parameter $\theta\in\Theta$, and suppose $\tilde{J}$, $\tilde{q}^{\pm}_{0}$, and $\tilde{q}_{1}$ are four given functions on $Q$. Assume $\tilde{J}$ satisfies the same regularity condition as for $J(\cdot,\cdot;\theta)$ in Assumption \ref{ass_3}, the same terminal and boundary conditions (\ref{ter_cond})$\sim$(\ref{bou_cond}) as for $J(\cdot,\cdot;\theta)$, and 
\begin{align*}
& \tilde{q}^{\pm}_{0}(x,t)=0,\forall (x,t)\in int(P^{\Xi^{\theta}}_{\pm}),\\
& \tilde{q}_{1}(x,t)=0,\forall (x,t)\in W^{\Xi^{\theta}}.
\end{align*}
Then, the following two statements are equivalent:\\
(i) $\tilde{J}$, $\tilde{q}^{\pm}_{0}$, and $\tilde{q}_{1}$ equal $J(\cdot,\cdot;\theta)$, $q^{\pm}_{0}(\cdot,\cdot;\theta)$, and $q_{1}(\cdot,\cdot;\theta)$.\\
(ii) For any admissible singular control $\eta$, the process
\begin{equation}
\label{Jq_mart}
\begin{aligned}
\tilde{M}:=\bigg\{\tilde{M}_{r}:=&e^{-\beta(r\wedge\tau-t)}\tilde{J}(X^{\eta}_{r\wedge\tau},r\wedge\tau)+\int_{t}^{r\wedge\tau}\!\!\!e^{-\beta(r'-t)}\big[H(X^{\eta}_{r'},r')-\tilde{q}_{1}(X^{\eta}_{r'},r')\big]dr'\\&+\int_{t}^{r\wedge\tau}\!\!\!e^{-\beta(r'-t)}\big[c^{+}(X^{\eta}_{r'},r')-\tilde{q}^{+}_{0}(X^{\eta}_{r'},r')\big]\circ d\eta^{+}_{r'}\\&+\int_{t}^{r\wedge\tau}\!\!\!e^{-\beta(r'-t)}\big[c^{-}(X^{\eta}_{r'},r')-\tilde{q}^{-}_{0}(X^{\eta}_{r'},r')\big]\circ d\eta^{-}_{r'},\ \forall r\in[t,T]\bigg\}
\end{aligned}
\end{equation}
is an $\{\mathcal{F}_{r}\}_{r\in[t,T]}$ martingale.
\end{theorem}

\begin{remark}
If we do not need to learn $q^{\pm}_{0}$ as mentioned in Remark \ref{remark_no_q0}, we can just set $\eta\equiv0$ and the martingale (\ref{Jq_mart}) reduces to
\begin{equation*}
\tilde{M}:=\bigg\{\tilde{M}_{r}:=e^{-\beta(r\wedge\tau-t)}\tilde{J}(X^{\eta}_{r\wedge\tau},r\wedge\tau)+\int_{t}^{r\wedge\tau}\!\!\!e^{-\beta(r'-t)}\big[H(X^{\eta}_{r'},r')-\tilde{q}_{1}(X^{\eta}_{r'},r')\big]dr'\bigg\},
\end{equation*}
which will be used in two of our examples.
\end{remark}

The main steps of our actor-critic algorithms are briefly stated as follows:\\
{\bf Critic:} Update the critic parameters for $J,q^{\pm}_{0},q_{1}$ using the sample under $\eta$ and the martingale (\ref{Jq_mart}), and update the critic parameters for $f$ using the sample under $\Xi^{\theta}$ and the martingale (\ref{pg_mart}).\\
{\bf Actor:} Update the actor parameters using the policy gradient $f$.

We present two examples below with  algorithms and numerical experiments.

\subsection{A two-sided control example}
\label{sub_example1}

Let us consider the problem (\ref{object_xi}) for a dividend and capital injection problem with mandatory capital injection at zero wealth, shown in Remark \ref{remark_app}. We assume $\beta,\mu,\sigma,\delta_{c},\delta_{d}$ are constants, and only $\mu$ is unknown. All wealth is liquidated via dividends at the terminal time, thus we have $F(x)=c^{-}x=\frac{-x}{1+\delta_{d}}$. The objective is now to minimize
\begin{equation*}
J(x,t;\xi):=\mathbb{E}_{x,t}\bigg[\int_{t}^{\tau}e^{-\beta(r-t)}\frac{1}{1-\delta_{c}}\circ d\xi^{+}_{r}+\int_{t}^{\tau}e^{-\beta(r-t)}\frac{-1}{1+\delta_{d}}\circ d\xi^{-}_{r}+e^{-\beta(\tau-t)}\frac{-X^{\xi}_{\tau}}{1+\delta_{d}}1_{\{\tau=T\}}\bigg],
\end{equation*}
where
\begin{equation*}
X^{\xi}_{r}=x+\mu(r-t)+\sigma (B_{r}-B_{t})+\xi^{+}_{r}-\xi^{-}_{r},\quad\forall r\in[t,\tau].
\end{equation*}
The HJB equations characterizing the optimal dividend and injection boundaries are given by
\begin{equation}
\label{hjb_1}
\begin{aligned}
&\min\{-\beta V(x,t)+\mathcal{A}V(x,t),\frac{1}{1-\delta_{c}}+V_{x}(x,t),\frac{-1}{1+\delta_{d}}-V_{x}(x,t)\}=0,\\
&V(x,T)=\frac{-x}{1+\delta_{d}},\quad\forall x\in[0,+\infty),\quad V_{x}(0,t)=\frac{-1}{1-\delta_{c}},\quad\forall t\in[0,T].
\end{aligned}
\end{equation}

\begin{remark}
For this problem, it is actually never optimal to inject capital unless necessary due to the discounting effect. The regularity and existence of a solution for the problem with fixed injection boundary at zero surplus is given in \cite{ferrari2019optimal}. To illustrate the effectiveness of our theory for two-sided singular control problems, we assume the agent is not aware of the fact that the injection boundary is optimal at zero surplus.
\end{remark}

A standard approach to numerically solve (\ref{hjb_1}) is to  approximate it by the penalty method, which solves
\begin{align*}
&-\beta V(x,t)+\mathcal{A}V(x,t)-K(\frac{1}{1-\delta_{c}}+V_{x}(x,t))^{-}-K(\frac{-1}{1+\delta_{d}}-V_{x}(x,t))^{-}=0,\forall (x,t)\in[0,\tilde{M}]\times[0,T],\\
&V_{x}(0,t)=\frac{-1}{1-\delta_{c}},\quad V_{x}(\tilde{M},t)=\frac{-1}{1+\delta_{d}},\quad V(x,T)=\frac{-x}{1+\delta_{d}},
\end{align*}
where $K$ and $\tilde{M}$ are sufficiently large. 

In our numerical experiment, the model parameters are set as $\mu=0.1, \sigma=0.2, \beta=0.05, \delta_{c}=0.1,\delta_{d}=0.05, T=1$, and we use the penalty approach with $\tilde{M}=1.2$, $K=2000$ and a $3200\times1600$ mesh grid to give a benchmark.

To design the policy network and the critic network for RL, we first introduce the time transformation $u(t):=1-\sqrt{1-t/T}$ to capture the potentially rapid variation of the boundaries near the terminal time. For the policy network, we parameterize the injection and dividend boundaries using $p$-th order Bernstein polynomials $B_{j,p}(u):=\binom{p}{j}u^j(1-u)^{p-j}$ with $2p$ parameters $\theta_{1,j}\ge 0$ and $\theta_{2,j}>0$
for $j=0,\ldots,p-1$:
\begin{equation*}
\Gamma_{\mathrm{inj}}^{\theta}(t)=\sum_{j=0}^{p-1}\theta_{1,j}B_{j,p}(u(t)),\quad
\Gamma_{\mathrm{div}}^{\theta}(t)=\Gamma_{\mathrm{inj}}^{\theta}(t)+\sum_{j=0}^{p-1}\theta_{2,j}B_{j,p}(u(t)).
\end{equation*}
The critic network is constructed given the parameterized $\Gamma^{\theta}_{inj}$ and $\Gamma^{\theta}_{div}$. In this example with only reflection boundaries, we only need to learn $J$ and $q_{1}$ by setting $\eta\equiv0$ in the martingale (\ref{Jq_mart}). Define the state transformation $y(x,t):=(x-\Gamma^{\theta}_{inj}(t))/(\Gamma^{\theta}_{div}(t)-\Gamma^{\theta}_{inj}(t))$. The value function $J$ in the waiting region where $x\in[\Gamma^{\theta}_{inj}(t),\Gamma^{\theta}_{div}(t)]$ is parameterized by
\begin{equation*}
J^{\zeta}(x,t;\theta)=-\frac{1}{1+\delta_{d}}x+\frac{\frac{1}{1-\delta_{c}}-\frac{1}{1+\delta_{d}}}{2}(\Gamma^{\theta}_{div}(t)-\Gamma^{\theta}_{inj}(t))[1-y(x,t)]^{2}+(1-u(t))N^{\zeta}(1-u(t),h(y(x,t)))
\end{equation*}
with $h(x):=3x^{2}-2x^{3}$ satisfying $h'(0)=h'(1)=0$ and $N^{\zeta}$ being a neural network with scalar output. The above parameterization extends linearly into the intervening regions. Such parameterization is $C^{1}$ in $x$ with the required terminal constraint. The $q_{1}$ function is linear in the intervening regions by definition, and can be parameterized by
\begin{equation*}
q_1^\iota(x,t;\theta)=\begin{cases}
\eta_{\mathrm{inj}}^\iota(1-u(t))+\beta \frac{1}{1-\delta_{c}}\bigl(x-\Gamma^{\theta}_{inj}(t)\bigr), & x<\Gamma^{\theta}_{inj}(t),\\
0, & \Gamma^{\theta}_{inj}(t)\le x\le \Gamma^{\theta}_{div}(t),\\
\eta_{\mathrm{div}}^\iota(1-u(t))+\beta \frac{1}{1+\delta_{d}}\bigl(x-\Gamma^{\theta}_{div}(t)\bigr), & x>\Gamma^{\theta}_{div}(t),
\end{cases}
\end{equation*}
where $N^{\iota}_{1}=(\eta_{\mathrm{inj}}^\iota,\eta_{\mathrm{div}}^\iota)$ is a neural network with output of $\mathbb{R}^{2}$. The policy gradient $f^{\phi}$ in the waiting region is parameterized by
\begin{equation*}
f^{\phi}(x,t;\theta)=(1-u(t))N^{\phi}(1-u(t),y(x,t)),
\end{equation*}
where $N^{\phi}$ is a neural network with output of $\mathbb{R}^{2p}$. The parameterization extends to the intervening region by copying the values at the boundaries. 

We use multi-step TD as in \cite{cheng2025deterministic} to learn $J^{\zeta}$ and $q^{\iota}_{1}$. Let $\mathcal R^\theta=\{W^{\Xi^\theta},P_-^{\Xi^\theta},P_+^{\Xi^\theta}\}$. For each region $R\in\mathcal R^\theta$, we simulate $B_{R}$ uncontrolled trajectories starting in $R$ under $\eta\equiv0$. Each trajectory is stopped when it reaches the boundary of its starting region or at maturity, whichever occurs first. For trajectory $\ell$ in region $R$, let $(X_{\ell,i},t_{\ell,i})_{i=0}^{n_\ell}$ denote its observations, including the stopped endpoint. For each starting index $i=0,\ldots,n_\ell-1$, set $j=\min\{i+L,n_\ell\}$ and define the TD residual by
\begin{equation*}
D_{\ell,i}^{\zeta,\iota}=J^\zeta(X_{\ell,i},t_{\ell,i};\theta)-e^{-\beta(t_{\ell,j}-t_{\ell,i})}J^{\zeta}(X_{\ell,j},t_{\ell,j};\theta)+\sum_{k=i}^{j-1}e^{-\beta(t_{\ell,k}-t_{\ell,i})}q_1^\iota(X_{\ell,k},t_{\ell,k};\theta)(t_{\ell,k+1}-t_{\ell,k}).
\end{equation*}
Let \(N_R=\sum_{\ell=1}^{B_R}n_\ell\) be the total number of TD starting points in region \(R\). We minimize using SGD the averaged TD loss
\begin{equation}
\label{multi_1}
\mathcal L_{\mathrm{TD}}(\zeta,\iota)=\frac13\sum_{R\in\mathcal R^\theta}\frac{1}{N_R}\sum_{\ell=1}^{B_R}\sum_{i=0}^{n_\ell-1}\bigl(D_{\ell,i}^{\zeta,\iota}\bigr)^2.
\end{equation}
We minimize the squared martingale loss (abbr. ML) to learn $f^{\phi}$. For a batch of $B$ trajectories under $\Xi^{\theta}$, we minimize using SGD the on-policy martingale loss 
\begin{align}
&\mathcal L_{\mathrm{ML}}(\phi)
=
\frac{\Delta t}{2B}
\sum_{\ell=1}^{B}\sum_{i=0}^{N-1}
\left\|
e^{-\beta t_i} f^\phi(X_{\ell,i},t_{\ell,i};\theta)
-
\sum_{k=i}^{N-1}G_k^{\ell,\iota,\theta}
\right\|_2^2,\label{ml_1}\\
&G_k^{\ell,\iota,\theta}=\frac{2e^{-\beta t_{\ell,k}}}{\sigma^2}\left[q_{1,\mathrm{div}}^\iota(t_{\ell,k})\,\nabla_\theta \Gamma_{div}^\theta(t_{\ell,k})\,\Delta\xi_k^--q_{1,\mathrm{inj}}^\iota(t_{\ell,k})\,\nabla_\theta \Gamma_{inj}^\theta(t_{\ell,k})\,\Delta\xi_k^+\right],\notag
\end{align}
where $q_{1,\mathrm{inj}}^\iota(t)$ and $q_{1,\mathrm{div}}^\iota(t)$ denote the one-sided limits of $q_1^\iota$ from the two intervening regions.

The pseudo-code Algorithm \ref{alg_1} for this example is as follows.
\begin{algorithm}[H]
\caption{RL algorithm for dividend and capital injection}
\label{alg_1}
\renewcommand{\algorithmicrequire}{\textbf{INPUT:}}
\begin{algorithmic}
\REQUIRE
Number of episodes $M$, number of mesh grids $N$, batch sizes $B_{R}$ and $B$, multi-step $L$, critic parameterizations $J^{\zeta},q^{\iota}_{1},f^{\phi}$ and actor parameterization $\Xi^{\theta}=(\Gamma^{\theta}_{inj},\Gamma^{\theta}_{div})$, initial learning rates and their learning rate schedule functions, actor evaluation grid $\mathcal G$. 
\STATE Initialize parameters $\zeta,\iota,\phi,\theta$.
\FOR {episode $m=1,2,\cdots,M$}
\STATE Simulate $3B_{R}$ uncontrolled trajectories under $\eta\equiv0$ and $B$ trajectories under $\Xi^{\theta}$.
\STATE Update critic parameters $\zeta$ and $\iota$ by minimizing (\ref{multi_1}) using SGD.
\STATE Update critic parameters  $\phi$ by minimizing  (\ref{ml_1}) using SGD.
\STATE Update actor parameters $\theta$ by $\theta\leftarrow\theta-\alpha^{\theta}l^{\theta}(m)\frac{1}{|\mathcal G|}
\sum_{(x,t)\in\mathcal G}f^\phi(x,t;\theta)$.
\ENDFOR
\end{algorithmic}
\end{algorithm}
In the numerical experiment, we set the polynomial order $p=3$, and all critic networks are fully connected neural networks with one hidden layer of $16$ neurons and tanh activation. The total number of episodes is $M=1000$; the numbers of mesh grids for $J,q_{1}$ and for $f$ are $64$ and $32$, respectively; we set $L=8$ and $B_{R}=B=192$. The initial critic and actor parameters are set as $(\alpha^{\zeta},\alpha^{\iota},\alpha^{\phi},\alpha^{\theta})=(0.0002,0.000025,0.0005,0.05*(1,1,1)^{\top}(1,1))$, and the learning rate schedule functions are $l^{\zeta}(m)=e^{-m/150},l^{\iota}(m)=e^{-m/250},l^{\phi}(m)=(1+m/200)^{-1},l^{\theta}(m)=e^{-m/200}$.

\begin{figure}[H]
\centering
\includegraphics[width=0.65\linewidth, height=1\textheight, keepaspectratio]{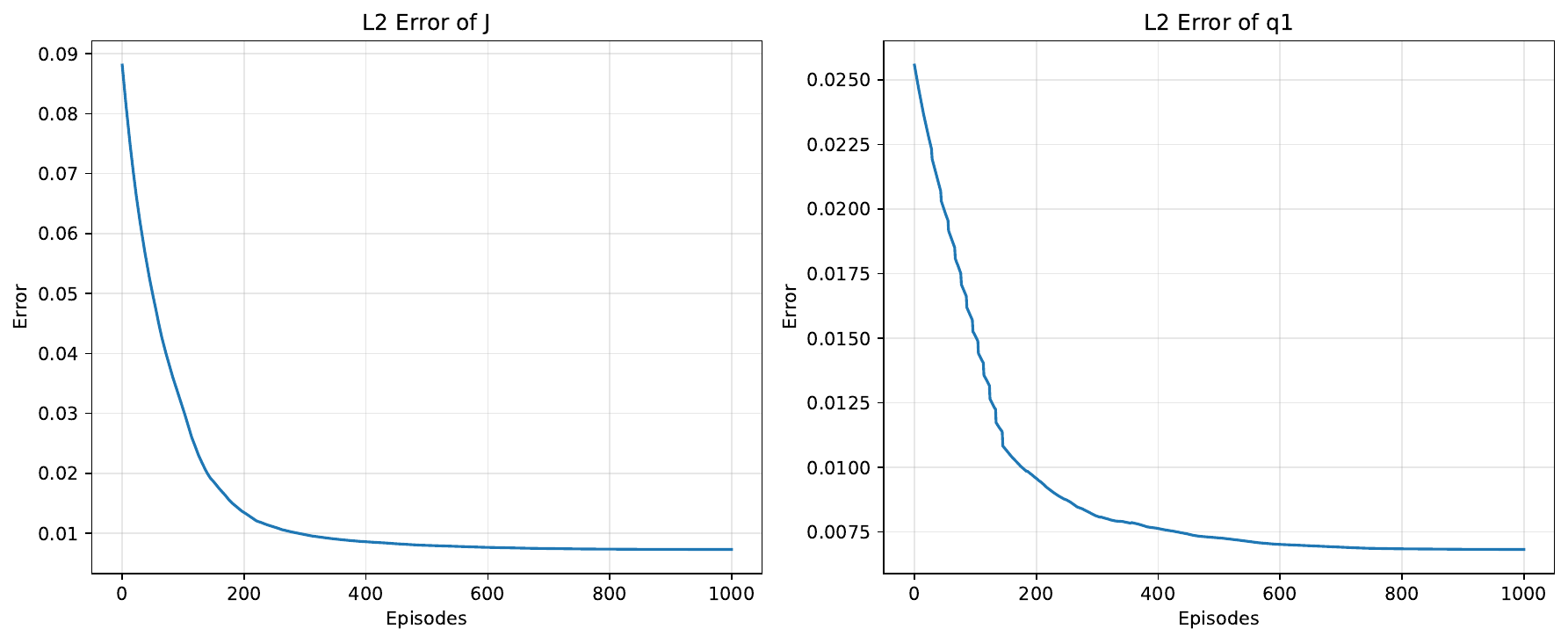}
\caption{L2 errors of the learned $V$ and $q_{1}$ relative to the benchmarks}
\label{L2_fi}
\end{figure}

\begin{figure}[H]
\centering
\includegraphics[width=0.95\linewidth, height=1\textheight, keepaspectratio]{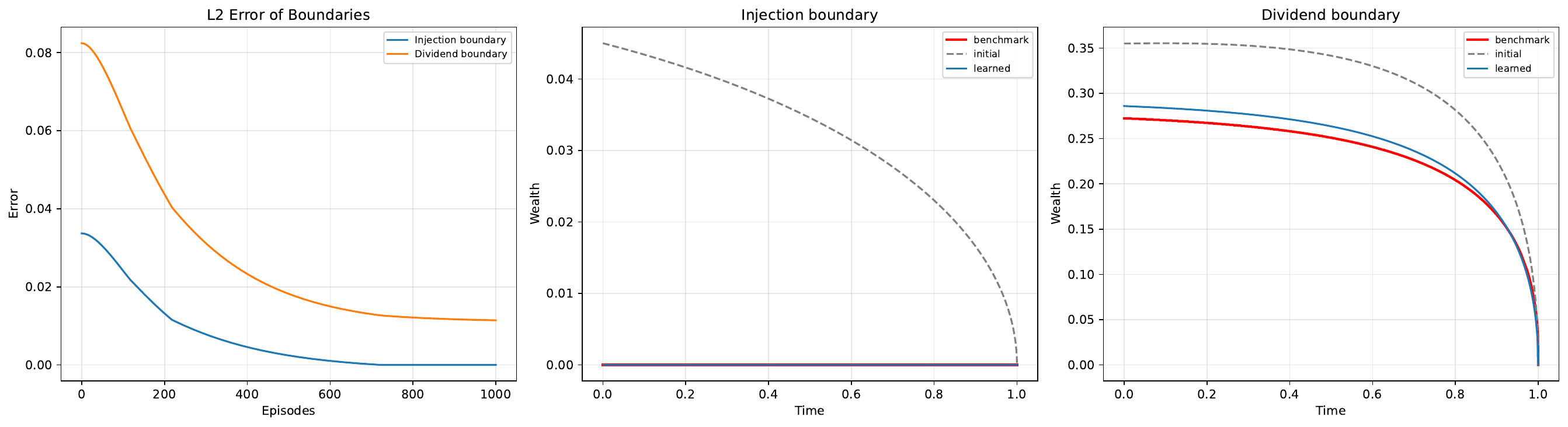}
\caption{Left: L2 errors of the learned boundaries relative to their benchmarks; Middle and Right: Comparison of the initial, learned, and benchmark boundaries.}
\label{boundaries_fi}
\end{figure}

The results are shown in Figures \ref{L2_fi}$\sim$\ref{boundaries_fi}.

\subsection{A multibarrier example}
\label{sub_example2}

In this subsection, we consider the infinite-horizon dividend/harvesting problem in \cite{junca2024optimal}. The objective can be rewritten as minimizing
\begin{equation*}
J(x;\xi)=\mathbb E_x\Big[\int_0^{\tau}e^{-\beta t}c(X_{t-}^\xi)\circ d\xi_t\Big],
\end{equation*}
where $\tau=\inf\{t>0|X_t^\xi<0\}$ is the bankruptcy time and
\begin{equation*}
X^{\xi}_{t}=x+\mu t+\sigma B_{t}-\xi_{t},\quad\forall t\in[0,\tau].
\end{equation*}
The HJB for this problem is
\begin{equation*}
\begin{cases}
\min\{\frac{\sigma^2}{2}V''(x)+\mu V'(x)-\beta V(x),c(x)-V'(x)\}=0,\quad x>0,\\
V(0)=0.
\end{cases}
\end{equation*}
We consider the same problem as \cite{junca2024optimal} with $\mu=2.4,\sigma=2,\beta=0.2$  and $c(x)=-\frac{0.3x^2}{0.5x^3-0.32x+0.2}$, and assume $\mu$ and $c(\cdot)$ are unknown. The benchmark is computed by the penalty method similar to the previous example with $\tilde{M}=8$, $K=2000$, and a $16000$ mesh grid.

We assume the agent is aware of the optimal solution structure that the waiting region is $[0,b^{*}_{1})\bigcup(b^{*}_{2},b^{*}_{3})$ for some constants $b^{*}_{i},i=1,2,3$. Therefore, the policy can be parameterized by $b^{\theta}_{1}=\theta_{1},b^{\theta}_{2}=\theta_{1}+\theta_{2},b^{\theta}_{3}=\theta_{1}+\theta_{2}+\theta_{3}$ with $\theta=(\theta_{1},\theta_{2},\theta_{3})\in(0,+\infty)^{3}$.

Given fixed $\theta$, denote the state transformations  $y_{1}(x)=x/b^{\theta}_{1}$ and $y_{2}(x)=(x-b^{\theta}_{2})/(b^{\theta}_{3}-b^{\theta}_{2})$. The value function $J$ is parameterized by
\begin{equation*}
J^{\zeta}(x;\theta)=\begin{cases}
A^{\zeta}_{1}h_{1}(y_{1}(x))+b^{\theta}_{1}(N^{\zeta}_{1})'(b^{\theta}_{1})h_{2}(y_{1}(x))+N^{\zeta}_{2}(y_{1}(x))h_{3}(y_{1}(x)),&\forall x\in[0,b^{\theta}_{1}),\\
A^{\zeta}_{1}+N^{\zeta}_{1}(x)-N^{\zeta}_{1}(b^{\theta}_{1}),&\forall x\in[b^{\theta}_{1},b^{\theta}_{2}],\\
A^{\zeta}_{2}+(A^{\zeta}_{3}-A^{\zeta}_{2})h_{1}(y_{2}(x))+(b^{\theta}_{3}-b^{\theta}_{2})(N^{\zeta}_{1})'(b^{\theta}_{3})h_{2}(y_{2}(x))\\\qquad\qquad+N^{\zeta}_{3}(y_{2}(x))h_{3}(y_{2}(x)),&\forall x\in(b^{\theta}_{2},b^{\theta}_{3}),\\
A^{\zeta}_{3}+N^{\zeta}_{1}(x)-N^{\zeta}_{1}(b^{\theta}_{3}),&\forall x\in[b^{\theta}_{3},+\infty)
\end{cases}
\end{equation*}
with $h_{1}(y):=2y-y^{2}$, $h_{2}(y):=y(y-1)$, $h_{3}(y)=y(y-1)^{2}$, $A^{\zeta}_{2}:=A^{\zeta}_{1}+N^{\zeta}_{1}(b^{\theta}_{2})-N^{\zeta}_{1}(b^{\theta}_{1})$, and $A^{\zeta}_{1},A^{\zeta}_{3}$ being two trainable scalar parameters, and $N^{\zeta}_{i},i=1,2,3$ being three neural networks with scalar output. The q-functions are parameterized by
\begin{align*}
&q^{\kappa}_{0}(x;\theta)=\begin{cases}
(1-y_{1}(x))N^{\kappa}_{1}(y_{1}(x)),& x\in[0,b^{\theta}_{1}),\\
(1-y_{2}(x))N^{\kappa}_{2}(y_{2}(x)), &x\in(b^{\theta}_{2},b^{\theta}_{3}),\\
0,& \text{else},
\end{cases}\\
&q^{\iota}_{1}(x;\theta)=\begin{cases}
N^{\iota}_{1}((x-b^{\theta}_{1})/(b^{\theta}_{2}-b^{\theta}_{1})),& x\in[b^{\theta}_{1},b^{\theta}_{2}],\\
N^{\iota}_{2}((x-b^{\theta}_{3})/(\tilde{M}-b^{\theta}_{3})), &x\in[b^{\theta}_{3},+\infty),\\
0,& \text{else},
\end{cases}
\end{align*}
where $N^{\kappa}_{i},i=1,2$ are two neural networks for $q_{0}$ with scalar output, and $N^{\iota}_{i},i=1,2$ are two neural networks for $q_{1}$ with scalar output. The policy gradient is parameterized by
\begin{equation*}
f^\phi(x;\theta)=\begin{cases}
y_1(x)N_1^\phi(y_1(x))(1,0,0)^{\top},&0\leq x<b_1^\theta,\\
N_1^\phi(1)(1,0,0)^{\top},&b_1^\theta\leq x\leq b_2^\theta,\\
N_1^\phi(1)(1,0,0)^{\top}+q^{\kappa}_{0}(b^{\theta}_{2}+;\theta)(1,1,0)^{\top}+y_2(x)N_2^\phi(y_2(x)),&b_2^\theta<x<b_3^\theta,\\
N_1^\phi(1)(1,0,0)^{\top}+q^{\kappa}_{0}(b^{\theta}_{2}+;\theta)(1,1,0)^{\top}+N_2^\phi(1),&x\geq b_3^\theta,
\end{cases}
\end{equation*}
where $N^{\phi}_{1}$ and $N^{\phi}_{2}$ are neural networks with scalar-valued and $\mathbb{R}^{3}$-valued outputs, respectively.

We use on-policy ML to learn $J^{\zeta}$. Specifically, we simulate $B$ trajectories under $\Xi^\theta$, and calculate the accumulated discounted control cost for each trajectory $\ell$ as $C_{\ell,t}=\int_{0}^{t}e^{-\beta s}c(X^\ell_{s-})\circ d\xi^\ell_s$, where $t\in[0,S_\ell]$ with $S_{\ell}=\tau_\ell\wedge S$ and $S$ being a prescribed simulation horizon. Then we minimize the following martingale loss with $\lambda_{J}$ set as $0.5$:
\begin{equation}
\mathcal L_{\mathrm{ML}}^J(\zeta)=\frac{1}{2B}\sum_{\ell=1}^{B}\Big[\left|J^\zeta(X^\ell_{0-};\theta)-C_{\ell,S_\ell}\right|^2+\lambda_J\int_0^{S_\ell}\left|e^{-\beta t}J^\zeta(X^\ell_t;\theta)-(C_{\ell,S_\ell}-C_{\ell,t})\right|^2dt\Big].\label{ML_J}
\end{equation}
We still use multi-step TD to learn $q_0^\kappa$ and $q_1^\iota$. Let $\mathcal W^\theta=\{(0,b_1^\theta),(b_2^\theta,b_3^\theta)\}$ and $\mathcal P^\theta=\{(b_1^\theta,b_2^\theta),(b_3^\theta,+\infty)\}$, and let $\mathcal R^\theta=\mathcal W^\theta\cup\mathcal P^\theta$. For $R\in\mathcal R^\theta$, we simulate $B_R$ trajectories under $\eta$, which is designed to make a jump of size $0.02$ times the width of $R$ (the width for $R=[b^{\theta}_{3},+\infty)$ is truncated by $\tilde{M}-b^{\theta}_{3}$) with probability $0.05$ at each grid point and remains constant otherwise. Still, each trajectory is stopped upon reaching the boundary of its starting region or at the prescribed simulation horizon $S$. For trajectory $\ell$ in region $R$, denote by $X_{\ell,k}^-$ and $X_{\ell,k}^+$ the states immediately before and after the jump at $t_{\ell,k}$, respectively, and by $(X_{\ell,n_\ell}^-,t_{\ell,n_\ell})$ the stopped endpoint. For each $i=0,\ldots,n_\ell-1$, set $j=\min\{i+L,n_\ell\}$ and define the multi-step TD residuals associated with the jumps and the uncontrolled evolution, respectively, by
\begin{align*}
D_{\ell,i}^{\mathrm{jump}}(\zeta,\kappa):=&\sum_{k=i}^{j-1}e^{-\beta(t_{\ell,k}-t_{\ell,i})}\bigg[J^\zeta(X_{\ell,k}^-;\theta)-J^\zeta(X_{\ell,k}^+;\theta)-C_{\ell,k}+\int_{X_{\ell,k}^+}^{X_{\ell,k}^-}q_0^\kappa(z;\theta)dz\bigg],\\
D_{\ell,i}^{\mathrm{unc}}(\zeta,\iota):=&J^\zeta(X_{\ell,i}^-;\theta)-e^{-\beta(t_{\ell,j}-t_{\ell,i})}J^{\zeta}(X_{\ell,j}^-;\theta)+\sum_{k=i}^{j-1}e^{-\beta(t_{\ell,k}-t_{\ell,i})}\big[J^\zeta(X_{\ell,k}^+;\theta)-J^\zeta(X_{\ell,k}^-;\theta)\\
&\qquad\qquad+q_1^\iota(X_{\ell,k}^+;\theta)(t_{\ell,k+1}-t_{\ell,k})\big],
\end{align*}
where $C_{\ell,k}$ is the observed control cost at $t_{\ell,k}$. Let $\mathcal I_\ell=\big\{i:\sum_{k=i}^{\min\{i+L,n_\ell\}-1}\Delta\eta_{\ell,k}>0\big\}$ be the set of starting indices whose multi-step window has at least one jump, and denote $N_R=\sum_{\ell=1}^{B_R}n_\ell$ and $\widetilde N_R=\sum_{\ell=1}^{B_R}|\mathcal I_\ell|$. Since $q_0$ vanishes in the action regions and $q_1$ vanishes in the waiting regions, we can learn $q_0^\kappa$ and $q_1^\iota$ by minimizing, respectively,
\begin{align}
\mathcal L_{\mathrm{TD}}^{q_0}(\kappa)=&\frac12\sum_{R\in\mathcal W^\theta}\frac{1}{\widetilde N_R}\sum_{\ell=1}^{B_R}\sum_{i\in\mathcal I_\ell}\bigl(D_{\ell,i}^{\mathrm{jump}}(\hat\zeta,\kappa)\bigr)^2,\label{multi_q0}\\
\mathcal L_{\mathrm{TD}}^{q_1}(\iota)=&\frac12\sum_{R\in\mathcal P^\theta}\frac{1}{N_R}\sum_{\ell=1}^{B_R}\sum_{i=0}^{n_\ell-1}\bigl(D_{\ell,i}^{\mathrm{unc}}(\hat\zeta,\iota)\bigr)^2.\label{multi_q1}
\end{align}
The policy gradient $f^{\phi}$ is still learned using on-policy ML, by minimizing
\begin{align}
&\mathcal L_{\mathrm{ML}}(\phi)=\frac{1}{2B}\sum_{\ell=1}^{B}\int_0^{\tau_\ell\wedge S}\Bigg\|e^{-\beta t}f^\phi(X_t^\ell;\theta)-\int_t^{\tau_\ell\wedge S}e^{-\beta s}dG_s^\ell\Bigg\|_2^2dt,\label{ml_2}\\
&dG^{\ell}_s=\frac{2}{\sigma^2}q^{\iota}_1(b_1^\theta+;\theta)(1,0,0)^{\top}dD_s^{\ell,1}+\frac{2}{\sigma^2}q^{\iota}_1(b_3^\theta+;\theta)(1,1,1)^{\top}dD_s^{\ell,3}+q^{\kappa}_0(b_2^\theta+;\theta)(1,1,0)^{\top}d\mathbf1_{\{s\geq\rho^{\ell}\}},\notag
\end{align}
where $D^{\ell,1}$ and $D^{\ell,3}$ denote the increments at $b^{\theta}_{1}$ and $b^{\theta}_{3}$, and $\rho^{\ell}$ is the time of reaching $b^{\theta}_{2}$.

The pseudo-code Algorithm \ref{alg_2} for this example is as follows.
\begin{algorithm}[H]
\caption{RL algorithm for multibarrier dividend/harvesting}
\label{alg_2}
\renewcommand{\algorithmicrequire}{\textbf{INPUT:}}
\begin{algorithmic}
\REQUIRE
Number of episodes $M$, number of mesh grids $N$, batch sizes $B_{J},B_{R}$ and $B$, multi-step $L$, critic parameterizations $J^{\zeta},q^{\iota}_{1},q^{\kappa}_{0},f^{\phi}$ and actor parameterization $\Xi^{\theta}=(b^{\theta}_{1},b^{\theta}_{2},b^{\theta}_{3})$, initial learning rates and learning rate schedule functions, actor evaluation grid $\mathcal G$. 
\STATE Initialize parameters $\zeta,\iota,\kappa,\phi,\theta$.
\FOR {episode $m=1,2,\cdots,M$}
\STATE Simulate $4B_{R}$ off-policy trajectories under $\eta$ and $4B_{J}+B$ on-policy trajectories under $\Xi^{\theta}$.
\STATE Update critic parameters $\zeta$ by minimizing (\ref{ML_J}) using Adam.
\STATE Update critic parameters $\iota$ and $\kappa$ by minimizing (\ref{multi_q1}) and (\ref{multi_q0}) using Adam.
\STATE Update critic parameters $\phi$ by minimizing  (\ref{ml_2}) using Adam.
\STATE Update actor parameters $\theta$ by $\theta\leftarrow\theta-\alpha^{\theta}l^{\theta}(m)\frac{1}{|\mathcal G|}
\sum_{x\in\mathcal G}f^\phi(x;\theta)$.
\ENDFOR
\end{algorithmic}
\end{algorithm}

\begin{figure}[H]
\centering
\includegraphics[width=0.95\linewidth, height=1\textheight, keepaspectratio]{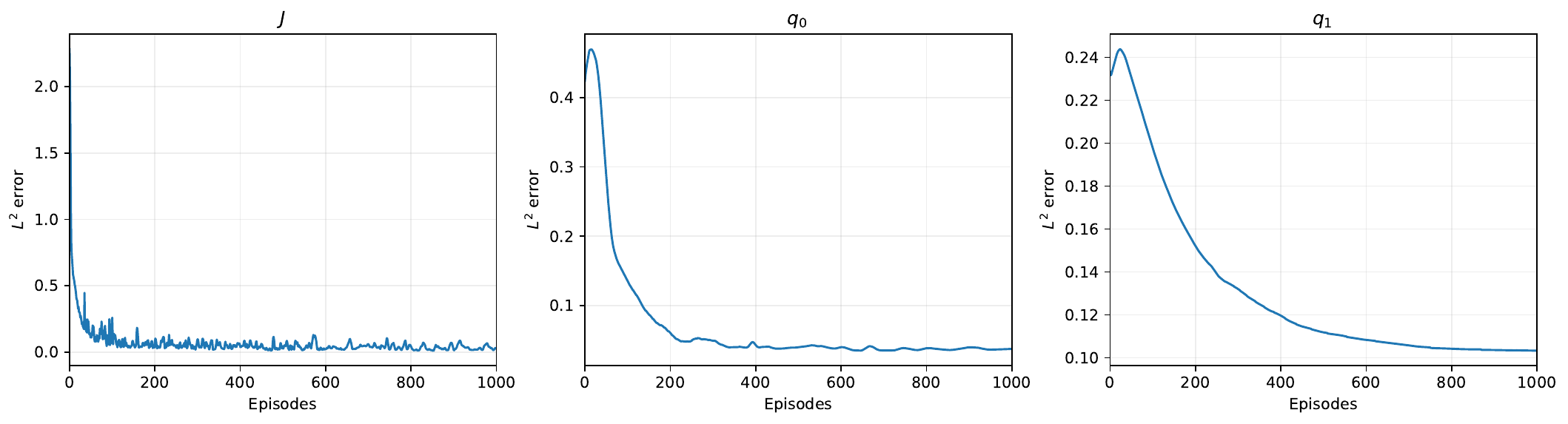}
\caption{L2 errors of the learned $V$, $q_{0}$ and $q_{1}$ relative to their benchmarks}
\label{multi_L2}
\end{figure}

\begin{figure}[H]
\centering
\includegraphics[width=0.95\linewidth, height=1\textheight, keepaspectratio]{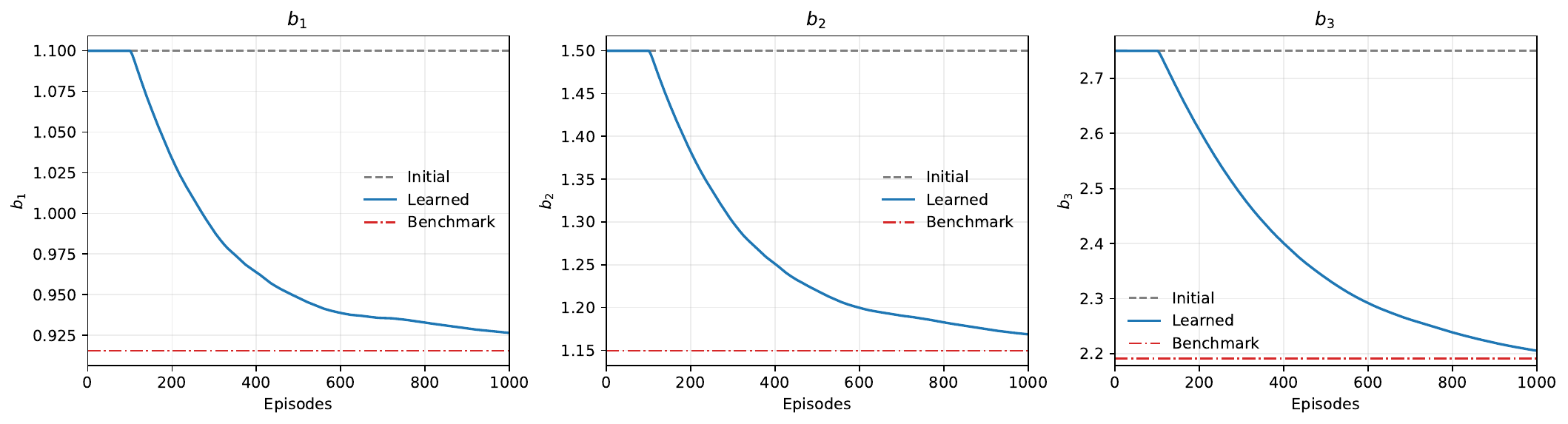}
\caption{Comparison of the initial, learned, and benchmark boundaries.}
\label{multi_boundaries}
\end{figure}

In the numerical experiment, all neural networks are fully connected with one hidden layer of $12$ neurons and tanh activation. The total number of episodes is $M=1000$, with the first $100$ warm-up episodes used only for critic learning. For multi-step TD, we set $L=16$ and $B_R=96$. For on-policy ML, we simulate $B_{J}=96$ trajectories from each region for learning $J$, and $B=24$ trajectories for learning $f$. The simulation horizon for both is set to $20$. The initial critic learning rates are set as $(\alpha^\zeta,\alpha^\kappa,\alpha^\iota,\alpha^\phi)=(0.012,0.008,0.00025,0.002)$, and the corresponding learning rate schedule functions are $l^\zeta(m)=e^{-m/350}$, $l^\kappa(m)=e^{-m/350}$, $l^\iota(m)=e^{-m/200}$, and $l^\phi(m)=(1+m/350)^{-1}$. For actor learning, the initial parameter is  $\theta^{(0)}=(1.1,0.4,1.25)^\top$, and the initial learning rate vector is $\alpha^\theta=0.01(1.2,0.7,3.8)^\top$, with exponential decay $l^\theta(m)=e^{-m/350}$. The results are shown in Figure \ref{multi_L2}$\sim$\ref{multi_boundaries}

\ \\
\textbf{Acknowledgements}: 
{\small
Xiang Yu is supported by the Hong Kong RGC General Research Fund (GRF) under grants no.15211524, no.15214125, no.15306523 and by the Research Centre
for Quantitative Finance at the Hong Kong Polytechnic University under grant no.P0042708.}

\bibliographystyle{abbrvnat}
\bibliography{references}
\end{document}